\pdfoutput=1
\documentclass[11pt]{amsart}
\usepackage[T1]{fontenc}
\usepackage{lmodern,amsmath,mathtools,amssymb,amsthm,microtype,booktabs,longtable,enumitem,graphicx}
\usepackage[a4paper,textwidth=150mm,textheight=235mm,centering]{geometry}
\usepackage{xcolor,tikz}
\usetikzlibrary{arrows.meta,positioning}
\usepackage[colorlinks=true,linkcolor=blue,citecolor=blue,urlcolor=blue]{hyperref}
\hypersetup{pdftitle={Positivity of odd diagonal Pade reciprocal coefficients},pdfauthor={Yizhe Feng, Weiguo Gao, Ming Li, Meiyue Shao}}
\numberwithin{equation}{section}
\newtheorem{theorem}{Theorem}[section]
\newtheorem{proposition}[theorem]{Proposition}
\newtheorem{lemma}[theorem]{Lemma}

\theoremstyle{remark}

\title[Odd diagonal Pad\'e reciprocal coefficients]{Positivity of odd diagonal Pad\'e reciprocal coefficients}
\author{Yizhe Feng}
\address[Yizhe Feng]{School of Mathematical Sciences, Fudan University, Shanghai 200433, China}
\email{yzfeng24@m.fudan.edu.cn}
\author{Weiguo Gao}
\address[Weiguo Gao]{School of Mathematical Sciences, Fudan University, Shanghai 200433, China}
\email{wggao@fudan.edu.cn}
\author{Ming Li}
\address[Ming Li]{School of Mathematical Sciences, Fudan University, Shanghai 200433, China}
\email{mingli23@m.fudan.edu.cn}
\author{Meiyue Shao}
\address[Meiyue Shao]{School of Data Science, Fudan University, Shanghai 200433, China}
\email{myshao@fudan.edu.cn}
\date{}
\begin{document}
\raggedbottom
\begin{abstract}
We prove that for every odd \(n\) the reciprocal of the denominator of the diagonal
\([n/n]\) Pad\'e approximant to the exponential has strictly positive Maclaurin
coefficients. This settles the diagonal case of a conjecture of Fasi and Higham
and implies the same positivity for the approximants themselves. For \(n\ge7\) the
proof starts from Cauchy's integral formula for a coefficient. The reciprocal is
expanded in powers of the Pad\'e error, and for each term of the expansion the
path of integration is moved to a curve on which the integrand is positive. Each
coefficient thereby becomes a sum of positive integrals, of tails of integrals over
the imaginary axis, and of a remainder, and we show that the positive integrals
outweigh the tails and the remainder. The degrees one, three and five are settled
by direct computation.
\end{abstract}
\maketitle

\section{Introduction}\label{sec:introduction}
\subsection{The main result}
The diagonal Pad\'e approximants to the exponential function are the rational
functions \(P_n/Q_n\), \(n\ge1\), where
\begin{equation}\label{definition}
 P_n(z)\coloneqq\sum_{j=0}^n c(n,j)z^j,\quad
 c(n,j)\coloneqq\dfrac{(2n-j)!\,n!}{(2n)!\,(n-j)!\,j!},\quad Q_n(z)\coloneqq P_n(-z).
\end{equation}
The function \(P_n/Q_n\) agrees with \(\mathrm{e}^z\) to the order \(2n\) at the origin, in the
sense that \(P_n(z)-\mathrm{e}^zQ_n(z)=O(z^{2n+1})\) (Proposition~\ref{prop:closedform}).
Since \(Q_n(0)=1\), the reciprocal \(1/Q_n\) is analytic near the origin, and this
paper determines the signs of its Maclaurin coefficients
\(b(n,k)\coloneqq[z^k]Q_n(z)^{-1}\), \(k\ge0\), for odd \(n\). Here and throughout,
\([z^k]f(z)\coloneqq f^{(k)}(0)/k!\) for a function \(f\) that is analytic near zero.

\begin{theorem}\label{thm}
For every positive odd integer \(n\) and every integer \(k\ge0\), \(b(n,k)>0\).
\end{theorem}

Theorem~\ref{thm} also gives the signs of the coefficients of the approximants
themselves, because every coefficient of \(P_n\) is positive. Multiplying
\(1/Q_n\) by \(P_n\) therefore gives
\begin{equation}\label{quotient-positive}
 [z^k](P_n/Q_n)=\sum_{j=0}^{\min(n,k)}c(n,j)b(n,k-j)>0 .
\end{equation}
The assumption that \(n\) is odd cannot be dropped. For instance,
\(Q_2(z)=1-z/2+z^2/12\) gives \([z^6]Q_2^{-1}=-1/1728\), and in fact \(1/Q_n\) has a
negative coefficient for every even \(n\). The reason is Pringsheim's theorem
\cite[Theorem~IV.6]{FS}, by which a power series with nonnegative coefficients and
finite radius of convergence \(R\) has a singularity at the point \(z=R\), whereas
for even \(n\) no zero of \(Q_n\) is positive (Lemma~\ref{lem:wronskian}).

\subsection{Background: a conjecture of Fasi and Higham and its counterexamples}
Theorem~\ref{thm} answers the diagonal case of a question about general Pad\'e
approximants. For integers \(m,n\ge0\), the \([m/n]\) approximant
\(R_{m,n}=P_{m,n}/Q_{m,n}\) to the exponential is determined by the normalization
\(Q_{m,n}(0)=1\) together with the conditions \(\deg P_{m,n}\le m\), \(\deg Q_{m,n}\le n\) and
\(Q_{m,n}(z)\mathrm{e}^z-P_{m,n}(z)=O(z^{m+n+1})\), so that \(P_n=P_{n,n}\) and \(Q_n=Q_{n,n}\).
By the last of these conditions, the first \(m+n+1\) Maclaurin coefficients of
\(R_{m,n}\) coincide with those of \(\mathrm{e}^z\), and hence they are positive. The
conditions say nothing, however, about the signs of the later coefficients, nor
about the signs of the coefficients of \(1/Q_{m,n}\).

Questions of this kind have a history in the study of absolute monotonicity, that
is, of the nonnegativity of a function and of all its derivatives on an interval.
In this context, van de Griend and Kraaijevanger \cite[Table~5.3]{GK86} found that the diagonal
approximants of degrees \(1,3,\dots,11\) have positive radii of absolute
monotonicity. More recently, Fasi and Higham \cite[Conjecture~3.2]{FH} conjectured that
every Maclaurin coefficient of \(Q_{m,n}^{-1}\) is positive whenever \(n\) is odd.
Their conjecture arose in the forward-error analysis of a scaling and squaring
algorithm for the matrix exponential, where it would simplify an error bound.

In this generality, however, the conjecture is false, and so is the corresponding
statement for the approximants themselves.\phantomsection\label{counterexamples}
For example, we have \([z^{37}]Q_{44,7}^{-1}<0\) and \([z^{1667}]R_{884,13}<0\).
The first of these inequalities is one of the exact counterexamples found by
Scardino \cite{Sc}, who thereby disproved the conjecture as it was stated. On the
positive side, Scardino proved the conjecture for numerator degree \(m=0\), and he
showed that, for each fixed odd \(n\) and all sufficiently large \(m\), all but
finitely many coefficients are positive. He also pointed out that the diagonal
case \(m=n\) remained open, and this is the case that Theorem~\ref{thm} settles.

\begin{figure}[t]
\centering
\begin{tikzpicture}[
 question/.style={draw=black!65,fill=black!3,rounded corners=2pt,
 text width=3.45cm,align=center,inner sep=5pt,font=\footnotesize,
 minimum height=1.55cm},
 reason/.style={font=\scriptsize,fill=white,inner sep=2pt},
 flow/.style={-{Stealth[length=1.8mm]},draw=black!65}]
\node[question] (rq) at (0,0) {General quotient\\
 \(m\ge0\), \(n\) odd\\\([z^k]R_{m,n}\ge0\)\\
 \hyperref[counterexamples]{False: \((884,13,1667)\)}};
\node[question] (bq) at (5,1.7) {General reciprocal\\
 \(m\ge0\), \(n\) odd\\\([z^k]Q_{m,n}^{-1}\ge0\)\\
 \hyperref[counterexamples]{False: \((44,7,37)\)}};
\node[question] (rd) at (5,-1.7) {Odd diagonal quotient\\
 \([z^k]R_{n,n}\ge0\)\\
 \hyperref[quotient-positive]{Consequence of Theorem~\ref*{thm}}};
\node[question,line width=.8pt] (bd) at (10,0) {Odd diagonal reciprocal\\
 \([z^k]Q_{n,n}^{-1}\ge0\)\\
 \hyperref[thm]{Theorem~\ref*{thm}}\\Strict positivity};
\draw[flow] (bq.west)--node[reason,above,sloped]{Multiply by \(P_{m,n}\)}(rq.north);
\draw[flow] (bq.east)--node[reason,above,sloped]{\(m=n\)}(bd.north);
\draw[flow] (rq.south)--node[reason,below,sloped]{\(m=n\)}(rd.west);
\draw[flow] (bd.south)--node[reason,below,sloped]{Multiply by \(P_n\)}(rd.east);
\end{tikzpicture}
\caption{The four assertions in their nonnegative forms. Each quantifies over all
indicated degrees and every \(k\ge0\). Arrows denote implications, and
counterexample triples specify \((m,n,k)\).}
\label{fig:questions}
\end{figure}
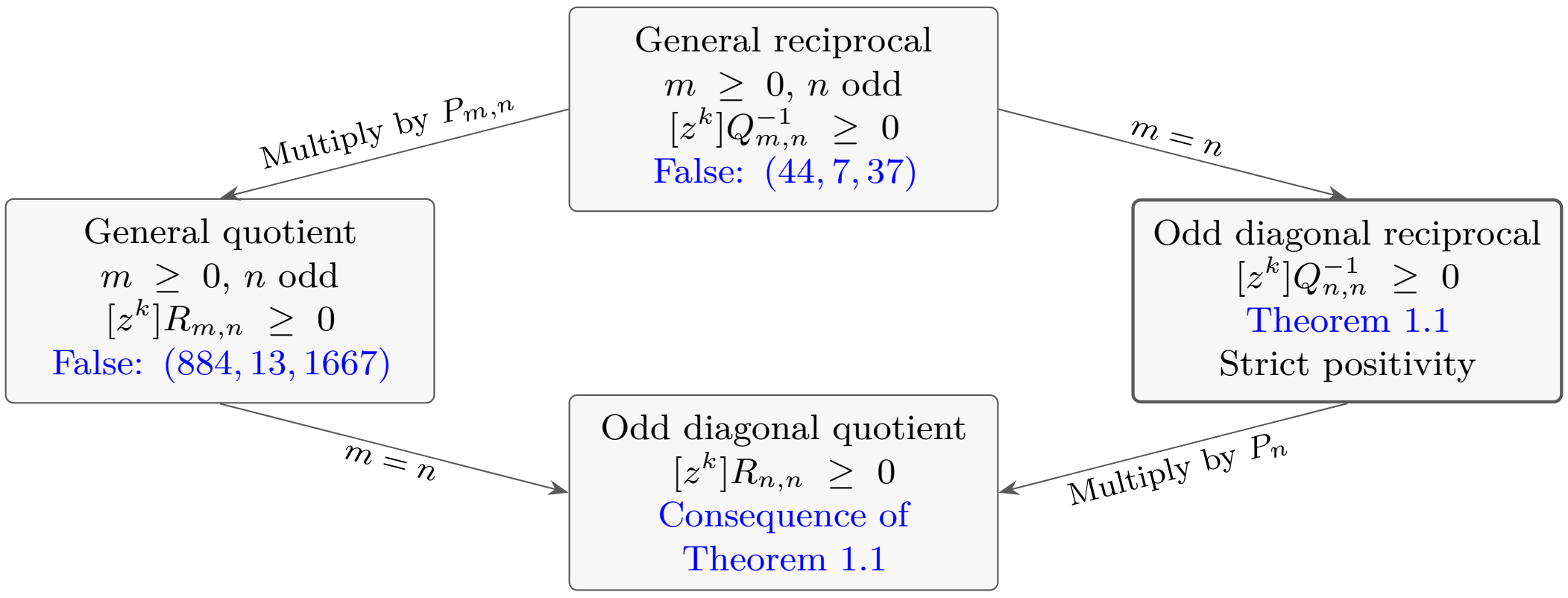

Figure~\ref{fig:questions} places Theorem~\ref{thm} among the four assertions that
have now been mentioned. Each box states one assertion in its nonnegative form.
The box at the top is the conjecture of Fasi and Higham, and the box on the left
is the corresponding statement for the approximants \(R_{m,n}\). Both are false, and
the triples \((m,n,k)\) in these two boxes are the counterexamples given above. The
box on the right is the diagonal case \(m=n\) of the conjecture, which is
Theorem~\ref{thm}, and the box at the bottom is the statement
\eqref{quotient-positive} for the diagonal approximants. An arrow leads from one
assertion to another that it implies. A statement about the reciprocals implies
the one about the approximants, because the coefficients of \(P_{m,n}\) are
positive, and a statement for all \(m\) implies the one for \(m=n\). Since the
arrows lead away from the two false assertions, their failure says nothing about
the diagonal, and both diagonal assertions hold.

\subsection{The degrees \texorpdfstring{\(n=1\), \(3\) and \(5\)}{n = 1, 3 and 5}: two explicit identities}\label{sub:small}
For the three smallest degrees, Theorem~\ref{thm} follows from explicit formulas for
\(1/Q_n\), and we prove it at once.

\begin{proof}[Proof of Theorem~\ref{thm} for \(n=1\), \(3\) and \(5\)]
We have to show that all Maclaurin coefficients of \(1/Q_n\) are positive. For \(n=1\)
this is clear, since \(Q_1(z)=1-z/2\) and hence \(1/Q_1(z)=\sum_{k\ge0}(z/2)^k\). For \(n=3\)
and \(n=5\) we write the reciprocal as a product of two power series
\begin{align*}
 \dfrac1{Q_3(z)}
 &=\biggl(1-\dfrac12z+\dfrac1{10}z^2-\dfrac1{120}z^3\biggr)^{-1}\\
 &=\biggl(1-\dfrac1{24000}z^6-\dfrac1{1728000}z^9\biggr)^{-1}\\
 &\quad\times\biggl(1+\dfrac12z+\dfrac3{20}z^2+\dfrac1{30}z^3+\dfrac7{1200}z^4
 +\dfrac1{1200}z^5+\dfrac1{14400}z^6\biggr)
\end{align*}
and
\begin{align*}
 \dfrac1{Q_5(z)}
 &=\biggl(1-\dfrac12z+\dfrac19z^2-\dfrac1{72}z^3+\dfrac1{1008}z^4
 -\dfrac1{30240}z^5\biggr)^{-1}\\
 &=\biggl(1-\dfrac1{1632960}z^6-\dfrac1{38407219200}z^{12}
 -\dfrac1{27653197824000}z^{15}\biggr)^{-1}\\
 &\quad\times\biggl(1+\dfrac12z+\dfrac5{36}z^2+\dfrac1{36}z^3
 +\dfrac5{1134}z^4+\dfrac{53}{90720}z^5+\dfrac1{15120}z^6
 +\dfrac1{155520}z^7\\
 &\qquad\quad+\dfrac1{1905120}z^8+\dfrac1{30481920}z^9+\dfrac1{914457600}z^{10}\biggr).
\end{align*}
In each identity the first equality is the definition \eqref{definition}. The second
equality holds because the product of \(Q_n(z)\) and the last factor is the polynomial
whose reciprocal stands before it, as one sees by multiplying out. It remains to
show that the two products have positive coefficients. In both of them the first
factor has the form \((1-u)^{-1}=\sum_{j\ge0}u^j\), where \(u\) is a polynomial with
nonnegative coefficients whose lowest term is \(cz^6\) with \(c>0\). Hence this factor
has nonnegative coefficients, and its coefficient at \(z^{6j}\) is at least \(c^j\) for
every \(j\ge0\). Moreover, the last factor has no negative coefficient, and its
coefficients in the degrees from \(0\) to \(5\) are positive. Therefore, for \(j\ge0\) and
\(0\le i\le5\), the coefficient of \(z^{6j+i}\) in the product is at least \(c^j\) times the
coefficient of \(z^i\) in the last factor, and so it is positive. Since every integer
\(k\ge0\) has the form \(6j+i\), this proves that \(b(n,k)>0\) for all \(k\ge0\).
\end{proof}

\subsection{Organization of the proof for \texorpdfstring{\(n\ge7\)}{n at least 7} and notation}
It remains to prove Theorem~\ref{thm} for \(n\ge7\). Here the proof uses complex
analysis, and it is arranged as a tree (Figure~\ref{fig:tree}). Section~\ref{sec:structure} explains
the idea and deduces Theorem~\ref{thm} from three propositions, which are proved
in Sections~\ref{sec:decomposition}, \ref{sec:tails} and~\ref{sec:final}. These
proofs use statements about the terms of an expansion of \(1/Q_n\), which are proved
in Section~\ref{sec:halfplane} from classical properties of \(P_n\) and \(Q_n\), and
these properties are derived in Section~\ref{sec:algebra}. Thus every section proves
statements that were used before it, and three routine estimates are deferred to
Appendix~\ref{app:proofs}. Throughout the paper, \(n\) is an odd positive integer
unless stated otherwise, and we abbreviate
\begin{equation}\label{constants}
 P\coloneqq P_n,\quad Q\coloneqq Q_n,\quad M\coloneqq2n+1,\quad \eta\coloneqq\dfrac{n!}{(2n)!},\quad
 C\coloneqq\dfrac{\eta^2}{M},\quad \tau\coloneqq C^{-1/M}.
\end{equation}
Moreover, \(\mathbb{H}\coloneqq\{\,\operatorname{Re} z>0\,\}\), and \(\log\) is the principal logarithm.

\section{The idea of the proof and its reduction to three propositions}\label{sec:structure}
In this section \(n\ge7\) is odd. We explain why the sign of \(b(n,k)\) is hard to see
and how the proof makes it visible, and we deduce Theorem~\ref{thm} from three
propositions.

\subsection{The difficulty: a coefficient is the integral of an oscillating function}
By Cauchy's formula, for every sufficiently small \(\varepsilon>0\),
\begin{equation}\label{cauchy}
 b(n,k)=\dfrac1{2\pi\mathrm{i}}\int_{|z|=\varepsilon}\dfrac{z^{-k-1}}{Q(z)}\,\mathrm{d}z
 =\dfrac1{2\pi}\int_{-\pi}^{\pi}\dfrac{z^{-k}}{Q(z)}\,\mathrm{d}\theta\quad(z=\varepsilon\mathrm{e}^{\mathrm{i}\theta}).
\end{equation}
On the circle, the factor \(z^{-k}\) turns \(k\) times around the origin. The integrand
therefore oscillates, and \(b(n,k)\) is what remains after the cancellation. For
\(n=7\) and \(k=20\), for example, the modulus of the integrand on the circle \(|z|=1\)
lies between \(0.6\) and \(1.7\), whereas \(b(7,20)=2.19\cdot10^{-19}\). In order to see
the sign of \(b(n,k)\), we have to replace the circle by a path on which nothing
cancels, that is, on which \(z^{-k}/Q(z)\) is positive.

For the function \(1/Q\) itself we cannot control such a path, because \(1/Q\) has \(n\)
poles in the right half-plane, and the path depends on the position of each of
them. The proof removes this obstacle in three steps, which rest on two classical
properties of \(P\) and \(Q\). The first property concerns the zeros.
\begin{lemma}[Zeros]\label{lem:stable}
For every \(n\ge1\), the polynomial \(P_n\) has no zeros in the closed half-plane
\(\operatorname{Re} z\ge0\). Equivalently, all zeros of \(Q_n\) lie in \(\operatorname{Re} z>0\).
\end{lemma}
The second property is a formula for the Pad\'e error, in terms of the function
\begin{equation}\label{Jdef}
 J(z)\coloneqq\int_{-1/2}^{1/2}\mathrm{e}^{zt}\omega(t)\,\mathrm{d}t,\quad\text{where}\quad
 \omega(t)\coloneqq\dfrac{(1/4-t^2)^n}{\int_{-1/2}^{1/2}(1/4-u^2)^n\,\mathrm{d}u}.
\end{equation}
Since \(\omega\) is an even probability density, the function \(J\) is entire and
even, with \(J(0)=1\), and \(J(x)=\int_{-1/2}^{1/2}\cosh(xt)\omega(t)\,\mathrm{d}t\ge1\) for real \(x\).
\begin{proposition}[Pad\'e error]\label{prop:closedform}
For every \(n\ge1\), odd or even,
\begin{equation}\label{closedform}
 P_n(z)-\mathrm{e}^zQ_n(z)=(-1)^{n+1}Cz^M\mathrm{e}^{z/2}J(z).
\end{equation}
\end{proposition}
Both statements are proved in Section~\ref{sec:algebra}. The sign \((-1)^{n+1}\) in
\eqref{closedform} is how the parity of \(n\) enters the proof. For odd \(n\), which
we assume again from now on, the right side of \eqref{closedform} is positive on
the positive real axis.

\subsection{Three steps: the imaginary axis, an expansion without poles, and curves of positivity}\label{sub:steps}
In the first step, the left half of the circle in \eqref{cauchy} is moved to the
imaginary axis. This is possible because, by Lemma~\ref{lem:stable}, the function
\(1/Q\) is analytic in the closed left half-plane, where it tends to zero at
infinity. The axis is a convenient place for an integral. Since \(P\) has real coefficients, we have
\(Q(\mathrm{i}y)=P(-\mathrm{i}y)=\overline{P(\mathrm{i}y)}\) for real \(y\), and hence
\begin{equation}\label{unimodular}
 \biggl|\dfrac{\mathrm{e}^{\mathrm{i}y}Q(\mathrm{i}y)}{P(\mathrm{i}y)}\biggr|=1\quad(y\in\mathbb R).
\end{equation}
For this reason all functions that occur below are bounded on the imaginary axis.

In the second step, \(1/Q\) is expanded in the right half-plane into terms without
poles. Since \(P/Q\) approximates \(\mathrm{e}^z\), the function \(\mathrm{e}^z/P\) approximates
\(1/Q\), and by Lemma~\ref{lem:stable} it has no poles in the closed right
half-plane. More precisely, \(\mathrm{e}^zQ=P(1-H)\), where
\begin{equation}\label{Hdef}
 H(z)\coloneqq1-\dfrac{\mathrm{e}^zQ(z)}{P(z)}=\dfrac{Cz^M\mathrm{e}^{z/2}J(z)}{P(z)}
\end{equation}
is the relative error of the Pad\'e approximation, and the second expression for
\(H\) is Proposition~\ref{prop:closedform}. Thus \(1/Q=(\mathrm{e}^z/P)\cdot1/(1-H)\),
and for every integer \(s\ge1\) the identity
\(1/(1-H)=\sum_{p=0}^{s-1}H^p+H^s/(1-H)\) gives
\begin{equation}\label{geometric}
 \dfrac1Q=\sum_{p=0}^{s-1}f_p+\dfrac{H^s}{Q},\quad f_p\coloneqq\dfrac{\mathrm{e}^zH^p}{P} .
\end{equation}
Each term \(f_p\) is analytic in the closed right half-plane, and it vanishes to the
order \(pM\) at the origin. Moreover, \(f_p\) is positive on the positive real axis,
because \(P\), \(J\) and \(C\) are positive there. In what follows, \(k\ge1\) is an integer,
and we stop the expansion at the first index \(s\) for which the last term vanishes
to an order of at least \(k\) at the origin, that is, at \(s\coloneqq\lceil k/M\rceil\). We
also let \(\ell_p\coloneqq k-pM\) for \(0\le p\le s-1\), so that \(sM\ge k\) and \(\ell_p\ge1\).

\begin{figure}[tbp]
\setlength{\captionindent}{0pt}
\begin{minipage}[c]{0.25\textwidth}
\includegraphics[width=\linewidth]{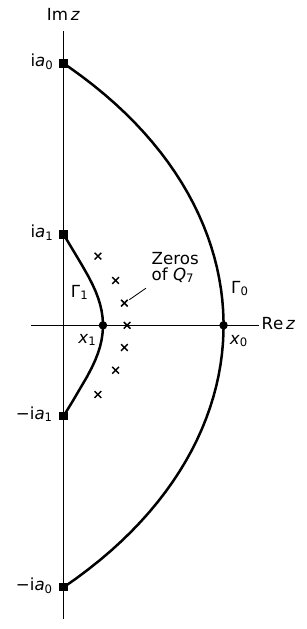}
\end{minipage}\hfill
\begin{minipage}[c]{0.25\textwidth}
\includegraphics[width=\linewidth]{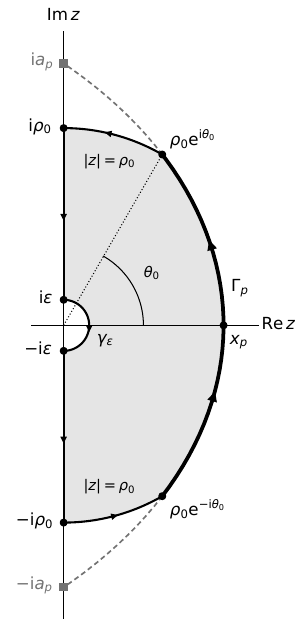}
\end{minipage}\hfill
\begin{minipage}[c]{0.42\textwidth}
\caption{The left panel shows the curves \(\Gamma_0\) and \(\Gamma_1\) for \(n=7\) and
\(k=20\), where \(M=15\), \(\ell_0=20\) and \(\ell_1=5\), drawn to scale. Each runs from
\(-\mathrm{i}a_p\) to \(\mathrm{i}a_p\) (squares) and crosses the positive real axis at \(x_p\)
(circle). The crosses are the zeros of \(Q_7\), the poles of \(1/Q_7\), whereas the
terms \(f_p\) have no singularities in the right half-plane. Here \(x_0=25.06\),
\(a_0=41.03\), \(x_1=6.16\) and \(a_1=14.21\). The right panel shows how \(\Gamma_p\)
replaces the half circle and a segment of the axis in the proof of
Proposition~\ref{prop:positive}, for \(p=0\), \(\theta_0=\pi/3\) and \(\varepsilon=4\). The
function \(f_p(z)z^{-k-1}\) is analytic on the shaded
region, which is bounded by the part of \(\Gamma_p\) with \(|\theta|\le\theta_0\)
(thick), by two arcs of the circle \(|z|=\rho_0\), by two segments of the imaginary
axis and by the half circle \(\gamma_\varepsilon\). As \(\theta_0\to\pi/2\), the corner
points move along \(\Gamma_p\) (dashed) to \(\pm\mathrm{i}a_p\), and the arcs shrink to
these points.}
\label{fig:contours}
\end{minipage}
\end{figure}

In the third step, the path of each term is moved to a curve on which the
integrand is positive. For a single term \(f_p\), the path that we could not find
for \(1/Q\) does exist. We show in Lemma~\ref{lem:curve} that, for \(0\le p\le s-1\),
there is a curve \(\Gamma_p\) in the right half-plane on which \(f_p(z)z^{-k}\) is
positive. It is symmetric about the real axis, and it is given by
\(z=\rho(\theta)\mathrm{e}^{\mathrm{i}\theta}\) with \(|\theta|\le\pi/2\), where \(\rho\) depends on \(p\) and
\(k\). It crosses the positive real axis at the point \(x_p\) at which the function
\(x\mapsto f_p(x)x^{-k}\) is smallest, and it ends at two points \(\pm\mathrm{i}a_p\) of the
imaginary axis. As Figure~\ref{fig:contours} shows, \(\Gamma_p\) takes
the place of the right half of the circle and of the segment of the imaginary
axis between \(-\mathrm{i}a_p\) and \(\mathrm{i}a_p\). Of the integral of \(f_p\) there remain the
integral along \(\Gamma_p\), which is positive, and the part over the axis beyond
\(\pm\mathrm{i}a_p\), which we call a tail. Finally, the last term \(H^s/Q\) of
\eqref{geometric} has poles in the right half-plane, and it stays on the imaginary
axis. Accordingly, we define the \emph{positive integrals}, the \emph{tails} and the
\emph{remainder} by
\begin{align}
 I_p&\coloneqq\dfrac1\pi\int_0^{\pi/2}f_p(z)z^{-k}\,\mathrm{d}\theta\quad(z=\rho(\theta)\mathrm{e}^{\mathrm{i}\theta}),
 \label{Ip}\\
 T_p&\coloneqq\dfrac1\pi\int_{a_p}^{+\infty}\operatorname{Im}\bigl(f_p(\mathrm{i}y)(\mathrm{i}y)^{-k}\bigr)\,\dfrac{\mathrm{d}y}{y},
 \label{Tp}\\
 R_k&\coloneqq\dfrac{d_k}2+\dfrac1\pi\int_0^{+\infty}
 \operatorname{Im}\biggl(\dfrac{H(\mathrm{i}y)^s}{Q(\mathrm{i}y)}(\mathrm{i}y)^{-k}\biggr)\,\dfrac{\mathrm{d}y}{y},
 \quad d_k\coloneqq\begin{cases}C^s,&k=sM,\\0,&k<sM.\end{cases}\label{Rk}
\end{align}
By the symmetry of \(\Gamma_p\), the number \(I_p\) is the integral of
\(f_p(z)z^{-k-1}/(2\pi\mathrm{i})\) over \(\Gamma_p\). In the remainder \(R_k\), the integral is
that of the last term \(H^s/Q\) over the imaginary axis, and \(d_k/2\) is what the right
half of the small circle contributes. This term occurs only for \(k=sM\), when
\(H^s/Q\) has the coefficient \(C^s\) at \(z^k\). Neither \(T_p\) nor \(R_k\) has a definite
sign.

\subsection{The three propositions and the proof of Theorem~\ref{thm} for \texorpdfstring{\(n\ge7\)}{n at least 7}}
The first proposition, which is proved in Section~\ref{sec:decomposition}, states
that the three steps account for all of \(b(n,k)\).
\begin{proposition}[Decomposition]\label{prop:decomposition}
The integrals that define \(T_p\) and \(R_k\) converge absolutely, and
\begin{equation}\label{decomposition}
 b(n,k)=\sum_{p=0}^{s-1}\bigl(I_p+T_p\bigr)+R_k .
\end{equation}
\end{proposition}
For \(n=7\) and \(k=20\), for example, we have \(s=2\), and the two positive integrals
are \(I_0=2.24\cdot10^{-22}\) and \(I_1=2.186\cdot10^{-19}\), whereas \(|T_0|<10^{-38}\),
\(|T_1|<10^{-26}\) and \(|R_{20}|<10^{-24}\). In general, \eqref{decomposition} shows
that \(b(n,k)\) is positive as soon as the positive integrals outweigh the tails
and the remainder, and there is a reason to expect this. On the curve \(\Gamma_p\)
the integrand \(f_p(z)z^{-k}\) is much larger at the point \(x_p\) than near the
endpoints \(\pm\mathrm{i}a_p\), where the tail begins. The second proposition, which is
proved in Section~\ref{sec:tails}, makes this precise.
\begin{proposition}[Tails]\label{prop:pairs}
Let \(n\ge7\) be odd and \(k\ge1\). For \(0\le p\le s-1\),
\begin{equation}\label{kappa}
 |T_p|\le\kappa_{\ell_p}I_p,\quad
 \kappa_\ell\coloneqq\dfrac{2}{\sqrt{\ell}\,(2\mathrm{e})^{\ell/2}},
\end{equation}
and hence \(I_p+T_p\ge(1-\kappa_{\ell_p})I_p>0\). Here
\(\kappa_1=0.857\ldots\,\), \(\kappa_2=0.260\ldots\,\), and \(\kappa_\ell\le\kappa_3<0.092\) for \(\ell\ge3\).
\end{proposition}
Thus every pair \(I_p+T_p\) in \eqref{decomposition} is positive, and it remains to
deal with the remainder. Its size is determined by the number \(\tau=C^{-1/M}\). By
\eqref{Hdef}, this is the distance from the origin at which \(C|z|^M=1\), so that
\(H\) ceases to be small. Accordingly, \(R_k\) is at most of the order
\(\tau^{-k}\log n\), whereas the last positive integral \(I_{s-1}\) exceeds \(\tau^{-k}\)
by a factor that grows with \(n\). The third proposition, which is proved in
Section~\ref{sec:final}, is the precise comparison.
\begin{proposition}[Remainder]\label{prop:remainder}
Let \(n\ge7\) be odd and \(k\ge2\), and put \(\ell\coloneqq\ell_{s-1}\). Then
\begin{equation}\label{remainderclaim}
 (1-\kappa_\ell)I_{s-1}+R_k>0 .
\end{equation}
\end{proposition}
These three propositions imply the theorem.

\begin{proof}[Proof of Theorem~\ref{thm} for odd \(n\ge7\)]
Since \(Q(z)=1-z/2+\cdots\,\), we have \(b(n,0)=1\) and \(b(n,1)=1/2\). Let
\(k\ge2\). By Propositions~\ref{prop:decomposition} and~\ref{prop:pairs}, every term of
the sum in
\begin{equation*}
 b(n,k)=\sum_{p=0}^{s-2}\bigl(I_p+T_p\bigr)+\bigl(I_{s-1}+T_{s-1}\bigr)+R_k
\end{equation*}
is positive, and \(I_{s-1}+T_{s-1}\ge(1-\kappa_\ell)I_{s-1}\) with \(\ell=\ell_{s-1}\). Hence
\(b(n,k)\ge(1-\kappa_\ell)I_{s-1}+R_k\), and the right side is positive by
Proposition~\ref{prop:remainder}.
\end{proof}

\begin{figure}[tbp]
\centering
\begin{tikzpicture}[x=1mm,y=1mm,
 stmt/.style={draw=black!65,fill=black!3,rounded corners=2pt,anchor=west,
 inner xsep=2.5pt,inner ysep=2.5pt,font=\scriptsize},
 link/.style={draw=black!65},
 shared/.style={draw=black!65,densely dashed}]
% columns: trunk at \xt, stepping stones at \xa, forks at \xf, leaves at \xb
\def\xt{36.4}\def\xa{38.6}\def\xf{90.9}\def\xb{93.1}
% leaves
\node[stmt] (A1) at (\xb,0) {Lemma~\ref{lem:curve}: The curve \(\Gamma_p\)};
\node[stmt] (A2) at (\xb,-4.8) {Proposition~\ref{prop:positive}: The integral along \(\Gamma_p\)};
\node[stmt] (B1) at (\xb,-10.6) {Proposition~\ref{prop:local}: A lower bound for \(I_p\)};
\node[stmt] (B2) at (\xb,-15.4) {Proposition~\ref{prop:height}: The two ends of \(\Gamma_p\)};
\node[stmt] (C1) at (\xb,-21.2) {Lemma~\ref{lem:tau}: The bounds for \(\tau\)};
\node[stmt] (C2) at (\xb,-26) {Lemma~\ref{lem:remainder}: The bounds for \(R_k\)};
\node[stmt] (C3) at (\xb,-30.8) {Lemma~\ref{lem:last}: A lower bound for \(I_{s-1}\)};
\node[stmt] (T1) at (\xb,-36.6) {Proposition~\ref{prop:structure}: The representation of \(f_p\)};
\node[stmt] (T2) at (\xb,-41.4) {Lemma~\ref{lem:convex}: The convexity of \(F_p\)};
\node[stmt] (T3) at (\xb,-46.2) {Lemma~\ref{lem:comparison}: The comparison with \(\delta\)};
\node[stmt] (F1) at (\xb,-52) {Lemma~\ref{lem:stable}: The zeros of \(P\) and \(Q\)};
\node[stmt] (F2) at (\xb,-56.8) {Proposition~\ref{prop:closedform}: The Pad\'e error};
\node[stmt] (F3) at (\xb,-61.6) {Lemma~\ref{lem:axis}: The imaginary axis};
% stepping stones
\node[stmt] (A) at (\xa,-2.4) {Proposition~\ref{prop:decomposition}: The decomposition};
\node[stmt] (B) at (\xa,-13) {Proposition~\ref{prop:pairs}: The tails};
\node[stmt] (C) at (\xa,-26) {Proposition~\ref{prop:remainder}: The remainder};
\node[stmt] (T) at (\xa,-41.4) {Section~\ref{sec:halfplane}: The terms \(f_p\)};
\node[stmt] (F) at (\xa,-56.8) {Section~\ref{sec:algebra}: The polynomials \(P\) and \(Q\)};
% root
\node[stmt,line width=.8pt] (root) at (0,-26) {Theorem~\ref{thm}: \(b(n,k)>0\)};
% branches from the root
\draw[link] (root.east) -- (C.west);
\draw[link] (\xt,-26) |- (A.west);
\draw[link] (\xt,-13) -- (B.west);
\draw[shared] (\xt,-26) |- (F.west);
\draw[shared] (\xt,-41.4) -- (T.west);
% forks to the leaves
\foreach \parent/\y/\children in {A/-2.4/{A1,A2},B/-13/{B1,B2},C/-26/{C1,C2,C3},T/-41.4/{T1,T2,T3},F/-56.8/{F1,F2,F3}}{
 \draw[link] (\parent.east) -- (\xf,\y);
 \foreach \child in \children
 \draw[link] (\xf,\y) |- (\child.west);}
\end{tikzpicture}
\caption{The proof of Theorem~\ref{thm} for odd \(n\ge7\) as a tree. Each of the
three propositions is proved from the statements attached to it. The dashed
branches carry the statements that all three proofs use, and these are proved in
the sections indicated.}
\label{fig:tree}
\end{figure}
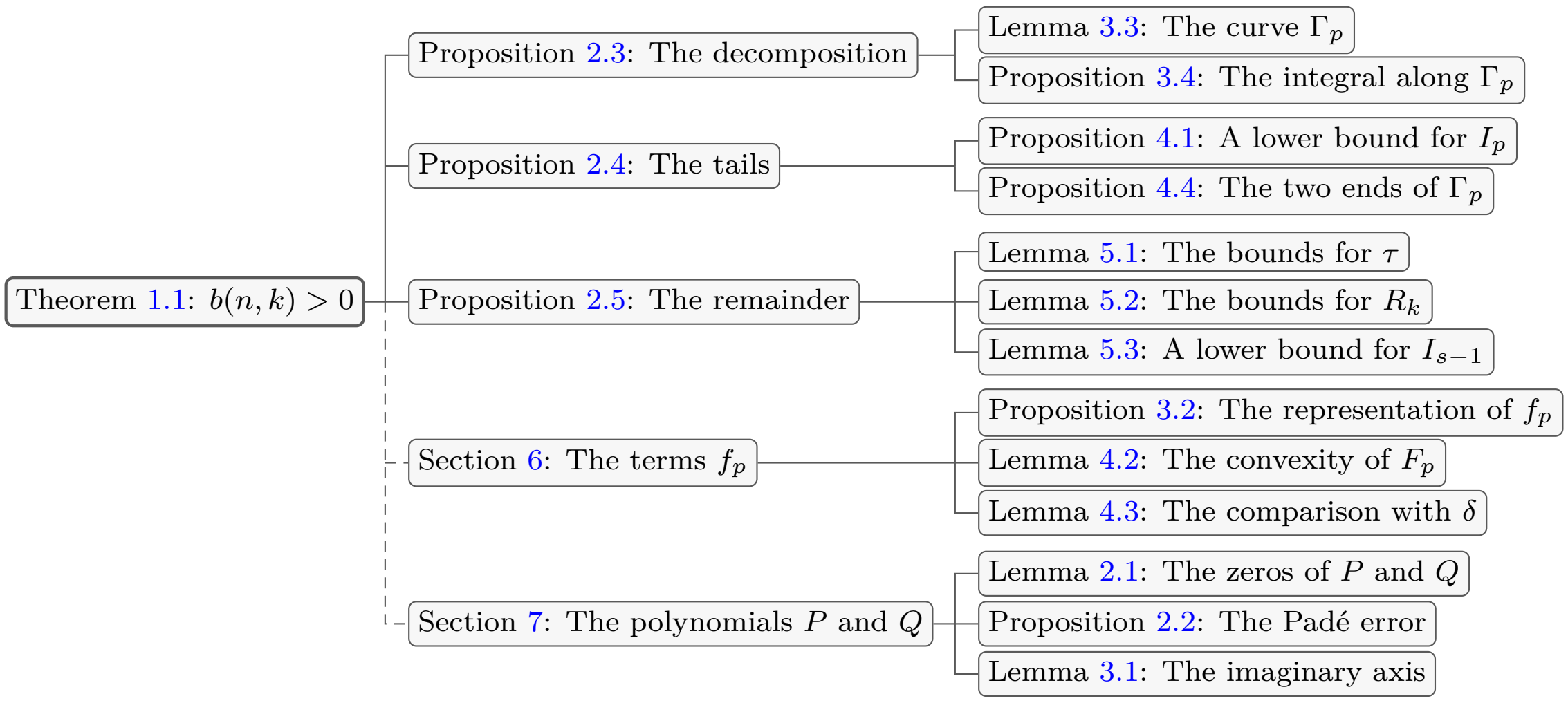

The degrees \(n=1\), \(3\) and \(5\) were treated in Section~\ref{sub:small}, which
completes the proof of Theorem~\ref{thm}. The rest of the paper proves the three
propositions, and Figure~\ref{fig:tree} shows how the statements that enter their
proofs depend on each other. The assumption \(n\ge7\) is needed only in
Lemma~\ref{lem:comparison} and in the numerical comparisons of
Section~\ref{sec:final}.

\section{Proof of the decomposition \texorpdfstring{\(b(n,k)=\sum_p(I_p+T_p)+R_k\)}{of b(n,k) into positive integrals, tails and remainder}}\label{sec:decomposition}
In this section we prove Proposition~\ref{prop:decomposition}. The proof has to
know the terms \(f_p\) in two places, namely on the imaginary axis, where the integrals
\(T_p\) and \(R_k\) are taken, and inside the right half-plane, where the curve
\(\Gamma_p\) has to be found. Sections~\ref{sub:axis} and~\ref{sub:terms} state what
we need in each of the two places. We then construct the curve
(Section~\ref{sub:curve}), express the integral along it by an integral over
the imaginary axis (Section~\ref{sub:integral}), and deduce the proposition
(Section~\ref{sub:decompproof}). From here until the end of
Section~\ref{sec:halfplane}, \(n\ge3\) is odd, and we say so when \(n\ge7\) is needed.

\subsection{The terms \texorpdfstring{\(f_p\)}{fp} on the imaginary axis: the phase \texorpdfstring{\(\delta\)}{delta}}\label{sub:axis}
By Lemma~\ref{lem:stable} there is \(d_0>0\) such that \(P\) has no zeros in
\(\{\,\operatorname{Re} z>-d_0\,\}\). Hence \(H\) and the terms \(f_p\) are analytic on this half-plane,
and on it \(\log P\) denotes the analytic branch with \(\log P(0)=0\). By
\eqref{unimodular}, the quotient \(\mathrm{e}^{\mathrm{i}y}Q(\mathrm{i}y)/P(\mathrm{i}y)\) has modulus \(1\) for real
\(y\), and we describe it by its phase. We write
\begin{equation}\label{delta-def}
 \dfrac{\mathrm{e}^{\mathrm{i}y}Q(\mathrm{i}y)}{P(\mathrm{i}y)}=\mathrm{e}^{\mathrm{i}\delta(y)},\quad\text{and we let}\quad
 A(y)\coloneqq|P(\mathrm{i}y)|=|Q(\mathrm{i}y)|,
\end{equation}
where \(\delta\) is the continuous real function with \(\delta(0)=0\), that is,
\(\delta(y)=y-2\operatorname{Im}\log P(\mathrm{i}y)\). The following lemma, which is proved in
Section~\ref{sec:algebra}, says that \(\delta\) increases, very slowly near the
origin and with a slope that grows to \(1\).
\begin{lemma}[The imaginary axis]\label{lem:axis}
Let \(n\ge3\) be odd, and let \(y>0\).
\begin{enumerate}[label=\textup{(\roman*)},leftmargin=2.2em]
\item The modulus satisfies \(A(y)^2\ge1+y^2/\bigl(4(2n-1)\bigr)\), and in particular
\(A(y)>1\).
\item The derivative of the phase is \(\delta'(y)=\eta^2y^{2n}/A(y)^2\).
\item The function \(\delta'\) is strictly increasing on \((0,+\infty)\), with
\(0<\delta'(y)<1\) and \(\delta'(y)\to1\) as \(y\to+\infty\). Moreover,
\begin{equation*}
 0<\delta(y)<y,\quad \delta(y)\le Cy^{M},\quad
 \delta'(y)\le\dfrac{y^2}{y^2+2n(n+1)} .
\end{equation*}
\end{enumerate}
\end{lemma}
From \eqref{Hdef}, \eqref{delta-def} and Lemma~\ref{lem:axis} we obtain, for
\(y>0\), the bounds
\begin{equation}\label{axisbounds}
 \begin{gathered}
 H(\mathrm{i}y)=1-\mathrm{e}^{\mathrm{i}\delta(y)},\quad |H(\mathrm{i}y)|\le\min(2,Cy^M),\\
 |Q(\mathrm{i}y)|\ge1,\quad |f_p(\mathrm{i}y)|\le\min(2,Cy^M)^p .
 \end{gathered}
\end{equation}
Here the first identity is the definition of \(H\) combined with
\eqref{delta-def}. It gives \(|H(\mathrm{i}y)|=2|\sin(\delta/2)|\le\min(2,\delta)\), and
\(\delta\le Cy^M\) by Lemma~\ref{lem:axis}(iii). The other two bounds follow from
\(|Q(\mathrm{i}y)|=A(y)\ge1\) and \(|f_p(\mathrm{i}y)|=|H(\mathrm{i}y)|^p/A(y)\).

The first identity in \eqref{axisbounds} also shows where \(H\) vanishes on the
imaginary axis. By Lemma~\ref{lem:axis}(iii), the function \(\delta\) is strictly
increasing on \([0,+\infty)\), with \(\delta(0)=0\) and \(\delta(y)\to+\infty\) as \(y\to+\infty\). For
each integer \(m\ge1\) we denote by \(t_m\) the point with
\begin{equation}\label{tm}
 \delta(t_m)=2\pi m ,
\end{equation}
so that \(t_1<t_2<\cdots\) are the points \(y>0\) at which \(H(\mathrm{i}y)=0\).

\subsection{The terms \texorpdfstring{\(f_p\)}{fp} in the right half-plane: a sum of elementary functions}\label{sub:terms}
In order to find the curve \(\Gamma_p\), we have to know where in the right
half-plane the function \(f_p(z)z^{-k}\) is positive, and for this we need a formula
for the logarithm of \(f_p\). Such a formula exists for the following reason. In the
open right half-plane \(f_p\) has no zeros, and its zeros on the imaginary axis are
known. They are the origin, of order \(pM\), and the points \(\pm\mathrm{i}t_m\), each of
order \(p\). A function of this kind is determined by its phase on the
imaginary axis, and this phase is expressed by \(\delta\). The result is that
\(\log f_p\) is built, with positive weights, from the functions
\(\lambda_t(z)\coloneqq\log(1+z^2/t^2)\), where \(t>0\) and \(\operatorname{Re} z>0\),
each of which is the logarithm of the simplest even function that vanishes at
\(\pm\mathrm{i}t\). The proof is given in Section~\ref{sec:halfplane}.

\begin{proposition}[Half-plane representation]\label{prop:structure}
For every \(p\ge0\) there is an analytic function \(F_p\) on \(\mathbb{H}\), which extends
analytically to a neighbourhood of \(0\) with \(F_p(0)=0\), such that
\begin{equation}\label{Fp}
 f_p(z)=C^pz^{pM}\mathrm{e}^{F_p(z)}\quad(\operatorname{Re} z>0),
\end{equation}
and such that
\begin{equation}\label{Fformula}
 F_p(z)=\dfrac z2+\dfrac{p+1}{2\pi}\int_0^{+\infty}\delta'(t)\lambda_t(z)\,\mathrm{d}t
 +p\sum_{m\ge1}\lambda_{t_m}(z)\quad(\operatorname{Re} z>0).
\end{equation}
For \(p=0\) we have \(F_0=z-\log P\). We write the integral and the sum in
\eqref{Fformula} as one integral against the positive measure \(\nu_p\) on
\((0,+\infty)\) that has the density \((p+1)\delta'(t)/(2\pi)\) and, in addition, a point
mass \(p\) at each \(t_m\). Then, for \(\operatorname{Re} z>0\),
\begin{equation}\label{structure}
 F_p(z)=\dfrac z2+\int_0^{+\infty}\lambda_t(z)\,\mathrm{d}\nu_p(t),
 \quad
 zF_p'(z)=\dfrac z2+\int_0^{+\infty}\dfrac{2z^2}{z^2+t^2}\,\mathrm{d}\nu_p(t).
\end{equation}
These formulas have four consequences.
\begin{enumerate}[label=\textup{(F\arabic*)},leftmargin=2.8em]
\item For every \(z\) in the open first quadrant,
\(\operatorname{Im}\bigl(zF_p'(z)\bigr)\ge(\operatorname{Im}z)/2>0\).
\item On the positive axis \(F_p\) is real, and the function \(x\mapsto xF_p'(x)\)
increases strictly from \(0\) to \(+\infty\), with a derivative of at least \(1/2\).
\item The function \(x\mapsto F_p(x)/x^2\) is strictly decreasing on \((0,+\infty)\).
\item For every \(y>0\) that is not one of the points \(t_m\), the function \(F_p\)
extends analytically to a neighbourhood of \(\mathrm{i}y\), and
\begin{equation}\label{boundaryphase}
 \operatorname{Im} F_p(\mathrm{i}y)=\beta_p(y)\coloneqq\dfrac{y+(p+1)\delta(y)}2+p\pi\biggl\lfloor\dfrac{\delta(y)}{2\pi}\biggr\rfloor .
\end{equation}
\end{enumerate}
\end{proposition}
The four consequences are what the construction of the curve uses. By
\eqref{Fp}, the phase of \(f_p(z)z^{-k}\) is \(\operatorname{Im} F_p(z)\) minus a multiple of
\(\arg z\). Property (F1) says that \(\operatorname{Im} F_p\) increases along every ray from the
origin into the first quadrant, (F2) locates the point \(x_p\) on the positive axis,
and (F4) gives the phase on the imaginary axis, where the curve ends.

\subsection{The curve \texorpdfstring{\(\Gamma_p\)}{Gamma p} on which \texorpdfstring{\(f_p(z)z^{-k}\)}{the integrand} is positive}\label{sub:curve}
In this subsection and the next, and again in Section~\ref{sec:tails}, we fix \(p\)
with \(0\le p\le s-1\), and we write
\(\ell\coloneqq\ell_p\), \(F\coloneqq F_p\) and \(\nu\coloneqq\nu_p\),
so that \(k=pM+\ell\) and \(\ell\ge1\). For \(\operatorname{Re} z>0\) let
\begin{equation}\label{Phi}
 \Phi(z)\coloneqq F(z)-\ell\log z+p\log C,\quad\text{so that}\quad
 \mathrm{e}^{\Phi(z)}=f_p(z)z^{-k}
\end{equation}
by \eqref{Fp}. We look for a curve on which \(\operatorname{Im}\Phi=0\), so that \(\mathrm{e}^\Phi>0\).

We first locate the point at which such a curve crosses the positive real axis. By
(F2), the function \(x\Phi'(x)=xF'(x)-\ell\) increases strictly from \(-\ell\) to \(+\infty\)
on \((0,+\infty)\). Hence \(\Phi\) has a unique critical point \(x_p\) on the positive axis,
and this point is characterized by
\begin{equation}\label{saddle}
 x_pF'(x_p)=\ell,\quad \Phi(x_p)=\min_{x>0}\Phi(x).
\end{equation}
Next we describe the point at which the curve will meet the imaginary axis. To this
end, let \(\beta_p(y)\) be defined for all \(y\ge0\) by the formula in
\eqref{boundaryphase}. Since \(\delta\) is continuous and strictly increasing, the
function \(\beta_p\) is strictly increasing and right-continuous on \([0,+\infty)\), with
\(\beta_p(0)=0\) and \(\beta_p(y)\to+\infty\). Hence we may define
\begin{equation}\label{ap}
 a_p\coloneqq\min\{\,y>0:\beta_p(y)\ge\ell\pi/2\,\}.
\end{equation}
The following lemma shows that \(x_p\) and \(\mathrm{i}a_p\) are joined by a curve on which
\(\operatorname{Im}\Phi=0\).

\begin{lemma}[The curve]\label{lem:curve}
For every \(\theta\in(0,\pi/2)\) there is exactly one \(\rho=\rho(\theta)>0\) such that
\begin{equation}\label{phaseeq}
 \operatorname{Im} F\bigl(\rho\mathrm{e}^{\mathrm{i}\theta}\bigr)=\ell\theta,\quad\text{that is,}\quad
 \operatorname{Im}\Phi\bigl(\rho\mathrm{e}^{\mathrm{i}\theta}\bigr)=0 .
\end{equation}
The function \(\rho\) is real-analytic on \((0,\pi/2)\). Setting \(\rho(0)\coloneqq x_p\) and
\(\rho(-\theta)\coloneqq\rho(\theta)\) extends it to an even real-analytic function on
\((-\pi/2,\pi/2)\), and \(\rho(\theta)\to a_p\) as \(\theta\to\pi/2\).
\end{lemma}
\begin{proof}
We first prove that \(\rho(\theta)\) exists and is unique. Fix \(\theta\in(0,\pi/2)\) and let
\(h(\rho)\coloneqq\operatorname{Im} F(\rho\mathrm{e}^{\mathrm{i}\theta})-\ell\theta\) for \(\rho>0\). We have to show that \(h\) has
exactly one zero. Since \(F\) is analytic near \(0\) with \(F(0)=0\), we have
\(h(\rho)\to-\ell\theta<0\) as \(\rho\to0\). Moreover, with \(z\coloneqq\rho\mathrm{e}^{\mathrm{i}\theta}\), the chain rule
and (F1) give
\begin{equation*}
 h'(\rho)=\operatorname{Im}\bigl(\mathrm{e}^{\mathrm{i}\theta}F'(z)\bigr)=\dfrac{\operatorname{Im}\bigl(zF'(z)\bigr)}\rho
 \ge\dfrac{\operatorname{Im} z}{2\rho}=\dfrac12\sin\theta .
\end{equation*}
Hence \(h\) is strictly increasing and \(h(\rho)\ge-\ell\theta+(\rho/2)\sin\theta\), so that \(h\)
has exactly one zero \(\rho(\theta)\). Since \(h\) is
a real-analytic function of \((\rho,\theta)\) whose derivative with respect to \(\rho\) is
positive, the implicit function theorem shows that \(\rho\) is real-analytic on
\((0,\pi/2)\).

We next consider the extension to \(\theta=0\). We show that near \(x_p\) the points with
\(\operatorname{Im}\Phi=0\) form the real axis and one analytic arc that crosses it at a right
angle. By \eqref{saddle} and (F2), the function \(x\Phi'(x)\) vanishes at \(x_p\) and
has a positive derivative there, so that \(\Phi'(x_p)=0\) and \(\Phi''(x_p)>0\). Hence
\(\Phi(z)-\Phi(x_p)=w(z)^2\) near \(x_p\), where \(w\) is analytic and real on the real
axis, with \(w(x_p)=0\) and \(w'(x_p)>0\). The function \(w\) maps a neighbourhood of
\(x_p\) conformally onto a disc around \(0\), and \(\operatorname{Im}\Phi=2\operatorname{Re} w\operatorname{Im} w\) vanishes
exactly where \(w\) is real or purely imaginary. The points at which \(w\) is real
form the real axis. The points at which \(w\) is purely imaginary form an analytic
arc through \(x_p\) that is symmetric about the real axis and perpendicular to it.
Near \(x_p\) this arc is therefore given by \(z=r(\theta)\mathrm{e}^{\mathrm{i}\theta}\) with an even
real-analytic function \(r\) and \(r(0)=x_p\). For small \(\theta>0\) the point
\(r(\theta)\mathrm{e}^{\mathrm{i}\theta}\) satisfies \eqref{phaseeq}, so that \(r(\theta)=\rho(\theta)\).

It remains to prove that \(\rho(\theta)\to a_p\) as \(\theta\to\pi/2\). Let \(0<y_1<a_p<y_2\) with \(y_1,y_2\notin\{t_m\}\). By the
definition of \(a_p\) and by strict monotonicity, \(\beta_p(y_1)<\ell\pi/2<\beta_p(y_2)\).
Moreover, by (F4), \(\operatorname{Im} F(y_i\mathrm{e}^{\mathrm{i}\theta})\to\beta_p(y_i)\) as \(\theta\to\pi/2\).
Hence, for \(\theta\) close to \(\pi/2\), the function \(h\) is negative at \(y_1\) and
positive at \(y_2\), so that \(y_1<\rho(\theta)<y_2\). Since \(y_1\) and \(y_2\) can be
chosen arbitrarily close to \(a_p\), the limit follows.
\end{proof}

We denote by \(\Gamma_p\) the curve \(\theta\mapsto\rho(\theta)\mathrm{e}^{\mathrm{i}\theta}\),
\(-\pi/2\le\theta\le\pi/2\), with \(\rho(\pm\pi/2)\coloneqq a_p\). This is the curve that was
announced in Section~\ref{sec:structure}. It runs from
\(-\mathrm{i}a_p\) through \(x_p\) to \(\mathrm{i}a_p\), it is symmetric about the real axis, and for
\(|\theta|<\pi/2\) the function \(\mathrm{e}^{\Phi}=f_p(z)z^{-k}\) is real and positive on
it. The positivity holds by \eqref{phaseeq} for \(0<\theta<\pi/2\), by symmetry for
\(\theta<0\), and at \(\theta=0\) because \(\Phi\) is real on the positive axis.
We also note, although the proof does not use it, that \(\mathrm{e}^{\Phi}\) decreases
along \(\Gamma_p\) from \(x_p\) to \(\pm\mathrm{i}a_p\). The reason is that near \(x_p\) we have
\(\Phi=\Phi(x_p)-(\operatorname{Im} w)^2\) on the curve, and that by (F1) the derivative
\(\Phi'=(zF'-\ell)/z\) has no zeros in the open first quadrant.

\subsection{The integral along \texorpdfstring{\(\Gamma_p\)}{Gamma p} expressed by an integral over the imaginary axis}\label{sub:integral}
Since \(\Gamma_p\) is not a closed curve around the origin, the integral along it is
not itself a Maclaurin coefficient. To state the precise relation, let \(f\) be
analytic near \(0\), and for small \(\varepsilon>0\) let
\begin{equation}\label{Aeps}
 \mathcal A_\varepsilon(f)\coloneqq\dfrac1{2\pi\mathrm{i}}\int_{\gamma_\varepsilon}f(z)z^{-k-1}\,\mathrm{d}z,
 \quad \gamma_\varepsilon: z=\varepsilon\mathrm{e}^{\mathrm{i}\theta}, -\dfrac\pi2\le\theta\le\dfrac\pi2,
\end{equation}
which is the contribution of the right half of a small circle to the coefficient of
\(z^k\).

\begin{proposition}[The positive integral]\label{prop:positive}
The number \(I_p\) defined in \eqref{Ip} satisfies \(0<I_p<+\infty\), and for all
sufficiently small \(\varepsilon>0\)
\begin{equation}\label{Ipidentity}
 I_p=\mathcal A_\varepsilon(f_p)+\dfrac1\pi\int_\varepsilon^{a_p}
 \operatorname{Im}\bigl(f_p(\mathrm{i}y)(\mathrm{i}y)^{-k}\bigr)\,\dfrac{\mathrm{d}y}{y}.
\end{equation}
\end{proposition}
\begin{proof}
The integrand in \eqref{Ip} is \(\mathrm{e}^{\Phi(z)}=f_p(z)z^{-k}\) with \(z\) on \(\Gamma_p\). It is
positive and bounded, because \(\rho\) is continuous on \([0,\pi/2]\) with values in
a compact subset of \((0,+\infty)\), and so \(0<I_p<+\infty\).

To prove \eqref{Ipidentity}, we apply Cauchy's theorem to the function
\(f_p(z)z^{-k-1}\) on the boundary of the shaded region in
Figure~\ref{fig:contours}. Let \(\theta_0\in(0,\pi/2)\), put \(\rho_0\coloneqq\rho(\theta_0)\), and
let \(\varepsilon\) be smaller than all values of \(\rho\). The outer part of the boundary
consists of the part of \(\Gamma_p\) with \(|\theta|\le\theta_0\) and of two arcs of the
circle \(|z|=\rho_0\), and the inner part of the two segments
\(\pm\mathrm{i}[\varepsilon,\rho_0]\) and of the half circle \(\gamma_\varepsilon\). On the upper
segment we have \(z=\mathrm{i}y\) and
\(f_p(z)z^{-k-1}\,\mathrm{d}z=f_p(\mathrm{i}y)(\mathrm{i}y)^{-k}\,\mathrm{d}y/y\), and on the lower segment the
integrand is the complex conjugate of this one, since
\(f_p(\bar z)=\overline{f_p(z)}\). Hence the two segments, both taken upwards,
contribute \(2\mathrm{i}\int_\varepsilon^{\rho_0}\operatorname{Im}\bigl(f_p(\mathrm{i}y)(\mathrm{i}y)^{-k}\bigr)\,\mathrm{d}y/y\), and
after division by \(2\pi\mathrm{i}\) Cauchy's theorem reads
\begin{equation*}
 \dfrac1{2\pi\mathrm{i}}\int_{\Gamma_p,|\theta|\le\theta_0}+\dfrac1{2\pi\mathrm{i}}\int_{\text{arcs}}
 =\mathcal A_\varepsilon(f_p)+\dfrac1\pi\int_\varepsilon^{\rho_0}
 \operatorname{Im}\bigl(f_p(\mathrm{i}y)(\mathrm{i}y)^{-k}\bigr)\,\dfrac{\mathrm{d}y}{y},
\end{equation*}
where the integrals on the left are of \(f_p(z)z^{-k-1}\,\mathrm{d}z=\mathrm{e}^{\Phi}\,\mathrm{d}z/z\).
On \(\Gamma_p\) we have \(\mathrm{d}z/z=\bigl(\rho'(\theta)/\rho(\theta)+\mathrm{i}\bigr)\,\mathrm{d}\theta\),
where \(\mathrm{e}^{\Phi}\) is real and even in \(\theta\), whereas \(\rho'/\rho\) is
odd. Hence the term with \(\rho'/\rho\) integrates to \(0\), and the first integral on
the left equals \((1/\pi)\int_0^{\theta_0}\mathrm{e}^{\Phi}\,\mathrm{d}\theta\).
Finally we let \(\theta_0\to\pi/2\). Then the arcs have length
\(2\rho_0(\pi/2-\theta_0)\to0\), while the integrand on them stays bounded, so that the
integral over the arcs tends to \(0\). Moreover, \(\rho_0\to a_p\) by
Lemma~\ref{lem:curve}, and \eqref{Ipidentity} follows.
\end{proof}

\subsection{Proof of Proposition~\ref{prop:decomposition} (Decomposition)}\label{sub:decompproof}
The proof follows the three steps of Section~\ref{sub:steps}. We first express
\(b(n,k)\) by an integral over the imaginary axis, then insert the expansion
\eqref{geometric} and subtract the identities \eqref{Ipidentity}, and finally let
\(\varepsilon\to0\).

\begin{proof}[Proof of Proposition~\ref{prop:decomposition}]
For the first step, let \(B\coloneqq1/Q\). This function is analytic on \(\operatorname{Re} z\le0\) by
Lemma~\ref{lem:stable}, and \(B(z)=O(|z|^{-n})\) at infinity. Fix \(\varepsilon>0\) smaller
than the modulus of every zero of \(Q\) and smaller than all values of the functions
\(\rho\) that belong to \(p=0,\dots,s-1\). In \eqref{cauchy} we split the circle
\(|z|=\varepsilon\) into \(\gamma_\varepsilon\) and its left half, and
we move the left half to the imaginary axis. By Cauchy's theorem in the region
\(\{\,\operatorname{Re} z<0, \varepsilon<|z|<R\,\}\), the integral over the left half equals the integral
over the two segments \(\pm\mathrm{i}[\varepsilon,R]\), both taken upwards, plus the integral
over the left half of the circle \(|z|=R\). The latter is \(O(R^{-n-k})\) and tends to
\(0\) as \(R\to+\infty\). The two segments combine as in the proof of
Proposition~\ref{prop:positive}, and we obtain
\begin{equation}\label{Brep}
 b(n,k)=\mathcal A_\varepsilon(B)+\dfrac1\pi\int_\varepsilon^{+\infty}
 \operatorname{Im}\bigl(B(\mathrm{i}y)(\mathrm{i}y)^{-k}\bigr)\,\dfrac{\mathrm{d}y}{y}.
\end{equation}

For the second step, recall that \(B=\sum_{p<s}f_p+BH^s\) by \eqref{geometric}. We insert this
into \eqref{Brep}, both in \(\mathcal A_\varepsilon\) and in the integral, and subtract the
identities \eqref{Ipidentity} for \(p=0,\dots,s-1\). Then the terms
\(\mathcal A_\varepsilon(f_p)\) cancel, and of the integral of \(f_p\) over
\((\varepsilon,+\infty)\) only the tail \(T_p\) remains. This gives
\begin{equation*}
 b(n,k)-\sum_{p<s}\bigl(I_p+T_p\bigr)=\mathcal A_\varepsilon(BH^s)
 +\dfrac1\pi\int_\varepsilon^{+\infty}\operatorname{Im}\bigl((BH^s)(\mathrm{i}y)(\mathrm{i}y)^{-k}\bigr)\,\dfrac{\mathrm{d}y}{y}.
\end{equation*}
All integrals involved converge absolutely at infinity,
because by \eqref{axisbounds} the integrands are at most \(2^py^{-k-1}\) and
\(2^sy^{-k-1}\) in absolute value.

For the third step, it remains to let \(\varepsilon\to0\) on the right side. By
\eqref{Hdef}, and since \(B(0)=1\), we have
\(B(z)H(z)^sz^{-k-1}=C^sz^{sM-k-1}\bigl(1+c_1z+O(z^2)\bigr)\) near \(0\),
with a real number \(c_1\). If \(sM>k\), this function is bounded near \(0\). Hence
\(\mathcal A_\varepsilon(BH^s)\to0\), the integral over the axis converges at \(0\), and
\(d_k=0\). If, on the other hand, \(sM=k\), then the function is
\(C^s\bigl(z^{-1}+c_1+O(z)\bigr)\). Since the integral of \(\mathrm{d}z/(2\pi\mathrm{i}z)\) over
\(\gamma_\varepsilon\) is \(1/2\), we obtain
\(\mathcal A_\varepsilon(BH^s)\to C^s/2=d_k/2\), and the integral over the axis
again converges at \(0\), because the imaginary part of
\((BH^s)(\mathrm{i}y)(\mathrm{i}y)^{-k}=C^s\bigl(1+c_1\mathrm{i}y+O(y^2)\bigr)\) is \(O(y)\). In both cases
the right side tends to \(R_k\), which proves \eqref{decomposition}.
\end{proof}

\section{Proof of the bound \texorpdfstring{\(|T_p|\le\kappa_{\ell_p}I_p\)}{} for the tails}\label{sec:tails}
In this section we prove Proposition~\ref{prop:pairs}. As in
Section~\ref{sub:curve}, we fix \(p\) with \(0\le p\le s-1\) and write
\(\ell=\ell_p\), \(F=F_p\) and \(\nu=\nu_p\). The proof compares the tail \(T_p\) and the
positive integral \(I_p\) with one and the same number, namely \(C^pa_p^{-\ell}\), which
by \eqref{axisbounds} bounds the integrand \(|f_p(\mathrm{i}y)|y^{-k}\) of the tail at its
starting point \(y=a_p\). We prove the three inequalities
\begin{equation}\label{threebounds}
 |T_p|\le\dfrac{C^pa_p^{-\ell}}{\pi\ell},\quad
 I_p\ge\dfrac{\mathrm{e}^{\Phi(x_p)}}{2\pi\sqrt\ell},\quad
 \mathrm{e}^{\Phi(x_p)}>C^pa_p^{-\ell}(2\mathrm{e})^{\ell/2}
\end{equation}
and we combine them in Section~\ref{sub:pairsproof}. The first inequality says that
the tail is no larger than its integrand suggests. It holds because
\(|f_p(\mathrm{i}y)|\le(Cy^M)^p\) by \eqref{axisbounds}. Since \(pM-k=-\ell\), the
definition \eqref{Tp} of \(T_p\) therefore gives
\(|T_p|\le(1/\pi)\int_{a_p}^{+\infty}C^py^{-\ell-1}\,\mathrm{d}y=C^pa_p^{-\ell}/(\pi\ell)\).
The second inequality says that \(I_p\) is not much smaller than the integrand at
the point \(x_p\), and the third says that the integrand at \(x_p\) is much larger
than at the ends of the curve. They are proved in Sections~\ref{sub:local}
and~\ref{sub:height}, and only the third requires \(n\ge7\).

\subsection{A lower bound for \texorpdfstring{\(I_p\)}{Ip} in terms of the integrand at the point \texorpdfstring{\(x_p\)}{xp}}\label{sub:local}
We show that along the curve the integrand cannot fall off too quickly.

\begin{proposition}[Local lower bound]\label{prop:local}
For \(0<\theta<\pi/2\) and \(z\coloneqq\rho(\theta)\mathrm{e}^{\mathrm{i}\theta}\) on the curve,
\begin{equation}\label{descent}
 \Phi(z)\ge\Phi(x_p)-\ell\theta\dfrac{\tan\theta}{\cos^2\theta},
 \quad\text{and consequently}\quad
 I_p\ge\dfrac{\mathrm{e}^{\Phi(x_p)}}{2\pi\sqrt{\ell}} .
\end{equation}
\end{proposition}
\begin{proof}
Write \(\rho\coloneqq\rho(\theta)\). Since \(|z|=\rho\) and \(\Phi\) is real on the curve, the
definition \eqref{Phi} gives
\begin{equation*}
 \Phi(z)=\operatorname{Re} F(z)-\ell\log\rho+p\log C=\Phi(\rho)-\bigl(F(\rho)-\operatorname{Re} F(z)\bigr),
\end{equation*}
and \(\Phi(\rho)\ge\Phi(x_p)\) by \eqref{saddle}. Moreover, \(\operatorname{Im} F(z)=\ell\theta\) by the phase
equation \eqref{phaseeq}. In order to prove the first inequality, it therefore
suffices to show that
\begin{equation}\label{termwise}
 F(\rho)-\operatorname{Re} F(z)\le\dfrac{\tan\theta}{\cos^2\theta}\operatorname{Im} F(z).
\end{equation}
By \eqref{structure}, the function \(F\) is the sum of the function \(z/2\) and of
an integral of the functions \(\lambda_t\) against the positive measure \(\nu\). Hence it
suffices to prove \eqref{termwise} for these functions in place of \(F\).

For the function \(z/2\), the left side of \eqref{termwise} is
\((\rho/2)(1-\cos\theta)=(\rho/2)\sin\theta\tan(\theta/2)\), and the imaginary part on the
right is \((\rho/2)\sin\theta\). The inequality holds because
\(\tan(\theta/2)\le\tan\theta\le(\tan\theta)/\!\cos^2\theta\).

For the function \(\lambda_t\), let \(u\coloneqq\rho^2/t^2\), so that
\(\lambda_t(z)=\log(1+u\mathrm{e}^{2\mathrm{i}\theta})\) and \(\lambda_t(\rho)=\log(1+u)\). Since
\(|1+u\mathrm{e}^{2\mathrm{i}\theta}|^2=(1+u)^2-4u\sin^2\theta\), the left side of \eqref{termwise} is
\(-(1/2)\log(1-\sigma)\) with \(\sigma\coloneqq4u\sin^2\theta/(1+u)^2\). Here
\(\sigma\le\sin^2\theta\), because \(4u\le(1+u)^2\). Hence \(1-\sigma\ge\cos^2\theta\) and
\(-\log(1-\sigma)\le\sigma/(1-\sigma)\le\sigma/\!\cos^2\theta\), so that the left side is at most
\begin{equation*}
 \dfrac{\sigma}{2\cos^2\theta}=\dfrac{\tan\theta}{\cos^2\theta}\cdot\dfrac{u\sin2\theta}{(1+u)^2},
\end{equation*}
where we used \(\sin^2\theta=(1/2)\sin2\theta\tan\theta\). On the other hand, the imaginary part
on the right of \eqref{termwise} is the angle \(\psi\coloneqq\arg(1+u\mathrm{e}^{2\mathrm{i}\theta})\), which lies
in \((0,\pi)\), and
\(\psi\ge\sin\psi=(u\sin2\theta)/|1+u\mathrm{e}^{2\mathrm{i}\theta}|\ge(u\sin2\theta)/(1+u)^2\),
because \(|1+u\mathrm{e}^{2\mathrm{i}\theta}|\le1+u\le(1+u)^2\). This proves \eqref{termwise} for
\(\lambda_t\), and hence the first inequality of \eqref{descent}.

It remains to prove the lower bound for \(I_p\). We insert the first inequality of \eqref{descent}
into \eqref{Ip} and substitute \(t=\tan\theta\), so that \(\mathrm{d}\theta=\mathrm{d}t/(1+t^2)\). Since
\(\theta\le\tan\theta=t\) and \(\cos^{-2}\theta=1+t^2\), the quantity subtracted in \eqref{descent}
is at most \(\ell t^2(1+t^2)\), and hence
\begin{equation*}
 \pi\mathrm{e}^{-\Phi(x_p)}I_p\ge\int_0^{+\infty}\mathrm{e}^{-\ell t^2(1+t^2)}\,\dfrac{\mathrm{d}t}{1+t^2}
 \ge\int_0^1\mathrm{e}^{-3\ell t^2}\,\mathrm{d}t .
\end{equation*}
Here the second inequality holds because, for \(0\le t\le1\), we have
\(t^2(1+t^2)\le2t^2\) and \(1/(1+t^2)\ge\mathrm{e}^{-t^2}\ge\mathrm{e}^{-\ell t^2}\).
Finally, the substitution \(u=\sqrt{3\ell}\,t\) and \(\ell\ge1\) give
\begin{equation*}
 \int_0^1\mathrm{e}^{-3\ell t^2}\,\mathrm{d}t=\dfrac1{\sqrt{3\ell}}\int_0^{\sqrt{3\ell}}\mathrm{e}^{-u^2}\,\mathrm{d}u
 \ge\dfrac1{\sqrt{3\ell}}\int_0^{\sqrt3}\mathrm{e}^{-u^2}\,\mathrm{d}u>\dfrac1{2\sqrt\ell},
\end{equation*}
because \(\int_0^{\sqrt3}\mathrm{e}^{-u^2}\,\mathrm{d}u=0.8735\ldots>\sqrt3/2\).
\end{proof}

\subsection{Comparison of the integrand at the point \texorpdfstring{\(x_p\)}{xp} with its size at the endpoint \texorpdfstring{\(a_p\)}{ap}}\label{sub:height}
It remains to compare the value of \(\mathrm{e}^{\Phi}\) at \(x_p\) with the number
\(C^pa_p^{-\ell}\). The two quantities live in different places. The endpoint \(a_p\) is
determined by the phase \(\delta\) on the imaginary axis, through \eqref{ap}, whereas
\(\Phi(x_p)\) is determined by the function \(F_p\) on the positive axis. We therefore
need two facts about \(F_p\) on the positive axis, which are proved in
Section~\ref{sec:halfplane}. The first is a convexity property, and the second is a
comparison of \(F_p\) with \(\delta\), which requires \(n\ge7\).

\begin{lemma}[Convexity]\label{lem:convex}
For every \(p\ge0\), the function \(F_p\) is strictly convex on \((0,+\infty)\) with
\(F_p(0)=0\), so that \(x\mapsto F_p(x)/x\) is increasing. Moreover,
\(F_p(x)\ge F_0(x)\ge x/2\) for \(x>0\).
\end{lemma}
\begin{lemma}[Comparison]\label{lem:comparison}
Let \(n\ge7\) be odd and \(p\ge0\). For every \(x>0\),
\begin{equation}\label{comparison}
 F_p(x)>\dfrac{x+(2p+1)\delta(x)}\pi .
\end{equation}
\end{lemma}
These lemmas give the third inequality in \eqref{threebounds}, which is part (iii)
of the next proposition.

\begin{proposition}[Height]\label{prop:height}
Let \(n\ge7\) be odd.
\begin{enumerate}[label=\textup{(\roman*)},leftmargin=2.2em]
\item The endpoint \(a_p\) satisfies \(\ell\pi\le a_p+(2p+1)\delta(a_p)\).
\item The value of \(F\) at the point \(a_p\) satisfies \(F(a_p)>\ell\).
\item For every \(x>0\), we have \(\mathrm{e}^{\Phi(x)}>C^pa_p^{-\ell}(2\mathrm{e})^{\ell/2}\).
\end{enumerate}
\end{proposition}
\begin{proof}
(i) By \eqref{ap} and the right-continuity of \(\beta_p\), we have
\(\beta_p(a_p)\ge\ell\pi/2\). In \eqref{boundaryphase} we use
\(\pi\lfloor\delta/2\pi\rfloor\le\delta/2\), which gives
\(\beta_p(y)\le\bigl(y+(2p+1)\delta(y)\bigr)/2\). With \(y=a_p\), the claim follows.

(ii) By Lemma~\ref{lem:comparison} and (i), we have
\(F(a_p)>\bigl(a_p+(2p+1)\delta(a_p)\bigr)/\pi\ge\ell\).

(iii) By \eqref{Phi}, we have
\(\mathrm{e}^{\Phi(x)}=C^px^{-\ell}\mathrm{e}^{F(x)}=C^pa_p^{-\ell}\exp\bigl(F(x)-\ell\log(x/a_p)\bigr)\),
and so we have to show that
\(F(x)-\ell\log(x/a_p)>(\ell/2)(1+\log2)\) for all \(x>0\).
Let \(u\coloneqq x/a_p\). We distinguish two cases. If \(u\le1\), then (F3) and (ii) give
\(F(x)\ge F(a_p)u^2>\ell u^2\), so that the left side exceeds \(\ell(u^2-\log u)\). Now the
function \(u^2-\log u\) has its minimum at \(u=1/\sqrt2\), where its value is
\((1+\log2)/2\). If, on the other hand, \(u\ge1\), then Lemma~\ref{lem:convex} and
(ii) give \(F(x)\ge F(a_p)u>\ell u\), so that the left side exceeds \(\ell(u-\log u)\). For
\(u\ge1\) the function \(u-\log u\) is at least \(1\), and \(1>(1+\log2)/2\).
\end{proof}

\subsection{Proof of Proposition~\ref{prop:pairs} (Tails)}\label{sub:pairsproof}
We combine the three inequalities \eqref{threebounds}, of which the second is
Proposition~\ref{prop:local} and the third is
Proposition~\ref{prop:height}(iii) with \(x=x_p\). Dividing the first by the other
two, we obtain
\begin{equation*}
 \dfrac{|T_p|}{I_p}<\dfrac{C^pa_p^{-\ell}}{\pi\ell}\cdot\dfrac{2\pi\sqrt\ell}{C^pa_p^{-\ell}(2\mathrm{e})^{\ell/2}}=\kappa_\ell .
\end{equation*}
This is \eqref{kappa}. The values of \(\kappa_1\), \(\kappa_2\) and \(\kappa_3\) are computed
directly, and \(\kappa_\ell\) decreases with \(\ell\). In particular \(\kappa_\ell<1\), which
proves Proposition~\ref{prop:pairs}.

\section{Proof of the inequality \texorpdfstring{\((1-\kappa_\ell)I_{s-1}+R_k>0\)}{} for the remainder}\label{sec:final}
In this section we prove Proposition~\ref{prop:remainder}. Throughout the section
we write \(\ell\coloneqq\ell_{s-1}=k-(s-1)M\) and \(r\coloneqq sM-k=M-\ell\), so that
\(1\le\ell\le M\) and \(0\le r\le M-1\),
and we measure both terms of \eqref{remainderclaim} in units of \(\tau^{-k}\). The
proof rests on three estimates, which are stated in
Section~\ref{sub:estimates} and proved in Appendix~\ref{app:proofs}.

\subsection{Bounds for the scale \texorpdfstring{\(\tau\)}{tau}, for the remainder \texorpdfstring{\(R_k\)}{Rk} and for the last positive integral \texorpdfstring{\(I_{s-1}\)}{}}\label{sub:estimates}
We begin with bounds for \(\tau\), which show that \(\tau\) is of the order of \(n\).
\begin{lemma}[Bounds for \(\tau\)]\label{lem:tau}
The number \(\tau\) satisfies \((4n/\mathrm{e})\mathrm{e}^{1/M}<\tau<M\).
\end{lemma}
For the remainder we need an upper bound for \(|R_k|\) when \(r\ge1\), and a lower
bound for \(R_k\) when \(r=0\), where \(R_k\) contains the term \(d_k/2=\tau^{-k}/2\).

\begin{lemma}[Bounds for \(R_k\)]\label{lem:remainder}
With \(r=sM-k\), the remainder \(R_k\) satisfies two bounds.
\begin{enumerate}[label=\textup{(\alph*)},leftmargin=2.2em]
\item If \(r\ge1\), then
\(|R_k|\le(\tau^{-k}/\pi)2^{r/M}(1/r+1/k)\).
\item If \(r=0\) and \(\tau\ge2\), then
\begin{equation*}
 R_k\ge\dfrac{\tau^{-k}}\pi\Bigl(\dfrac\pi2-c_n\Bigr),\quad\text{where}\quad
 c_n\coloneqq1+\log\dfrac\tau2+\dfrac4{\tau^2}+\dfrac{2+\log2}M .
\end{equation*}
\end{enumerate}
\end{lemma}
Finally we bound the last positive integral from below. By
Proposition~\ref{prop:local}, this amounts to a lower bound for \(\Phi\) on the
positive axis, and since \(F_{s-1}\ge F_0\) there by Lemma~\ref{lem:convex}, only the
function \(F_0=x-\log P\) matters.
\begin{lemma}[The last positive integral]\label{lem:last}
For \(t>0\) let
\(\Lambda(t)\coloneqq\inf_{x>0}\bigl(F_0(x)-t\log(x/\tau)\bigr)\).
\begin{enumerate}[label=\textup{(\alph*)},leftmargin=2.2em]
\item With \(\ell=\ell_{s-1}\), the last positive integral satisfies
\(I_{s-1}\ge\tau^{-k}\mathrm{e}^{\Lambda(\ell)}/(2\pi\sqrt\ell)\).
\item The function \(\Lambda\) is concave, and
\(\Lambda(t)\ge t\log\bigl(\mathrm{e}\tau/(2t)\bigr)\) for every \(t>0\).
\item If \(n\ge7\), then \(\Lambda(M)>0.35n+1\).
\end{enumerate}
\end{lemma}

\subsection{Proof of Proposition~\ref{prop:remainder} (Remainder) in three cases}
By Lemma~\ref{lem:last}(a), the left side of \eqref{remainderclaim}, multiplied by
\(\pi\tau^k\), is at least
\begin{equation}\label{reduction}
 (1-\kappa_\ell)\dfrac{\mathrm{e}^{\Lambda(\ell)}}{2\sqrt\ell}+\pi\tau^kR_k ,
\end{equation}
and it suffices to show that this quantity is positive. We call its first term the main
term. By Lemma~\ref{lem:tau} we have \(\mathrm{e}\tau>4n\ge28\), so that
\(\tau>10\), and Lemma~\ref{lem:remainder}(b) is applicable. We distinguish
three cases. In the first two,
\(r=M-\ell\ge1\), and Lemma~\ref{lem:remainder}(a) gives
\(\pi\tau^k|R_k|\le2^{r/M}(1/r+1/k)<2(1/r+1/k)\).

Suppose first that \(\ell=1\). Since \(k\ge2\) and \(k=(s-1)M+1\), we have \(s\ge2\) and
\(k\ge M+1=2n+2\), and moreover \(r=2n\). Hence
\(\pi\tau^k|R_k|<2\bigl(1/(2n)+1/(2n+2)\bigr)<2/n\).
On the other hand, Lemma~\ref{lem:last}(b) with \(t=1\) gives
\(\mathrm{e}^{\Lambda(1)}\ge\mathrm{e}\tau/2>2n\),
and \(1-\kappa_1>0.14\), so that the main term exceeds \(0.14n\). Since \(0.14n^2>2\) for
\(n\ge7\), the main term is larger than the bound for the remainder.

Suppose next that \(2\le\ell\le M-1\). Then \(1\le r\le M-2\) and \(k\ge\ell=M-r\). We first bound the
remainder. If \(r=1\), then \(k\ge M-1\), and since \(M\ge15\) we obtain
\(\pi\tau^k|R_k|\le2^{1/M}\bigl(1+1/(M-1)\bigr)\le2^{1/15}\cdot15/14<1.13\).
If \(r\ge2\), then
\begin{equation*}
 \pi\tau^k|R_k|<2\biggl(\dfrac1r+\dfrac1{M-r}\biggr)\le2\biggl(\dfrac12+\dfrac1{M-2}\biggr)
 \le2\biggl(\dfrac12+\dfrac1{13}\biggr)<1.16 .
\end{equation*}
Here the second inequality holds because the first bracket is a
convex function of \(r\) that is symmetric about \(M/2\), so that on \([2,M-2]\) it is
largest at the endpoints. We next bound the main term. Since \(\Lambda\) is concave and
\(2\le\ell\le M\), we have \(\Lambda(\ell)\ge\min\bigl({\Lambda(2),\Lambda(M)}\bigr)\), and
Lemma~\ref{lem:last}(b) and (c) give
\(\mathrm{e}^{\Lambda(2)}\ge(\mathrm{e}\tau/4)^2>n^2\) and
\(\mathrm{e}^{\Lambda(M)}>\mathrm{e}^{0.35n+1}\).
Both lower bounds, divided by \(\sqrt{2n}\), increase with \(n\), and at \(n=7\) they
exceed \(13\) and \(8.4\). Since \(\sqrt\ell\le\sqrt{2n}\) and \(1-\kappa_\ell\ge1-\kappa_2>0.73\), the
main term therefore exceeds \(0.365\cdot8.4>3\), which is larger than both bounds for
the remainder.

Suppose finally that \(\ell=M\). Then \(r=0\) and \(k=sM\), and Lemma~\ref{lem:remainder}(b) gives
\(\pi\tau^kR_k\ge\pi/2-c_n\).
We first bound \(c_n\). Since \(10<\tau<M\) and \(M\ge15\), we have
\(\log(\tau/2)<\log(M/2)=\log({n+1/2})\),
\(4/\tau^2<0.04\) and \((2+\log2)/M<0.18\),
so that \(c_n<\log({n+1/2})+1.23\).
Next, since \(1-\kappa_M>0.9\) and \(\mathrm{e}^{\Lambda(M)}>\mathrm{e}^{0.35n+1}\), the main term exceeds
\(\vartheta(n)\coloneqq0.45\mathrm{e}^{0.35n+1}/\sqrt{2n+1}\).
It therefore suffices to show that
\(\vartheta(n)+\pi/2>\log({n+1/2})+1.23\).
For \(n=7\) this is true, because \(\vartheta(7)>3.6\) and
\(3.6+1.57>3.25>\log7.5+1.23\). For \(n>7\) we compare both sides with their values at
\(n=7\). On the left, the inequality \((1+q)^{-1/2}\ge\mathrm{e}^{-q/2}\) for \(q\ge0\) gives
\begin{equation*}
 \dfrac{\vartheta(n)}{\vartheta(7)}
 =\mathrm{e}^{0.35(n-7)}\biggl(1+\dfrac{2(n-7)}{15}\biggr)^{-1/2}
 \ge\mathrm{e}^{(0.35-1/15)(n-7)}\ge1+0.28(n-7),
\end{equation*}
so that \(\vartheta(n)\ge3.6+(n-7)\). On the right, the concavity of the logarithm gives
\(\log({n+1/2})\le\log7.5+(n-7)/7.5\).
Hence, when \(n\) increases from \(7\), the left side of the required inequality grows
by at least \(n-7\) and the right side by less.

Thus \eqref{reduction} is positive in all three cases, which proves
Proposition~\ref{prop:remainder}.

\section{The terms \texorpdfstring{\(f_p\)}{fp} in the right half-plane: proofs of Proposition~\ref{prop:structure} and of Lemmas~\ref{lem:convex} and~\ref{lem:comparison}}\label{sec:halfplane}
In this section we prove the three statements about the functions \(F_p\). The
starting point is the formula \eqref{Hdef} for \(H\). With the function
\begin{equation*}
 g(z)\coloneqq\dfrac z2-\log P(z)\quad(\operatorname{Re} z>-d_0),
\end{equation*}
it reads \(H=Cz^M\mathrm{e}^{g}J\), and since \(\mathrm{e}^z/P=\mathrm{e}^{z/2}\mathrm{e}^{g}\), the terms
\(f_p=\mathrm{e}^zH^p/P\) become
\begin{equation}\label{fpg}
 f_p(z)=C^pz^{pM}\exp\Bigl(\dfrac z2+(p+1)g(z)\Bigr)J(z)^p .
\end{equation}
Thus \(F_p\) has to be \(z/2+(p+1)g+p\log J\), and we have to study the two
functions \(g\) and \(\log J\). We express \(g\) by an integral over the imaginary axis, write \(J\) as a product
over its zeros, and then prove the three statements.

\subsection{A Poisson integral for the function \texorpdfstring{\(g=z/2-\log P\)}{g}}\label{sub:poisson}
On the imaginary axis the function \(g\) is described by the phase \(\delta\). Since
\(\delta(y)=y-2\operatorname{Im}\log P(\mathrm{i}y)\), we have \(\operatorname{Im} g(\mathrm{i}y)=\delta(y)/2\). The following
formula recovers \(g\) inside the right half-plane from these boundary values.
\begin{proposition}[Poisson formula]\label{prop:poisson}
For \(\operatorname{Re} z>0\),
\begin{equation}\label{poisson}
 g(z)=\dfrac1{2\pi}\int_0^{+\infty}\delta'(t)\lambda_t(z)\,\mathrm{d}t
 =\dfrac1{2\pi}\int_0^{+\infty}\delta'(t)\log\biggl(1+\dfrac{z^2}{t^2}\biggr)\,\mathrm{d}t .
\end{equation}
\end{proposition}
\begin{proof}
We first prove a formula for \(g'\), and then integrate it from \(0\) to \(z\).
The function \(g'=1/2-P'/P\) is rational, and by
Lemma~\ref{lem:stable} it is analytic and bounded on \(\operatorname{Re} z\ge0\). Fix
\(\zeta\in\mathbb{H}\), and for \(R>|\zeta|\) let \(D_R\coloneqq\{\,|w|<R, \operatorname{Re} w>0\,\}\). Since
\(2\zeta/(w^2-\zeta^2)=1/(w-\zeta)-1/(w+\zeta)\), where \(\zeta\in D_R\) and \(-\zeta\notin D_R\),
Cauchy's integral formula gives
\(2\pi\mathrm{i}g'(\zeta)=\int_{\partial D_R}2\zeta g'(w)/(w^2-\zeta^2)\,\mathrm{d}w\).
As \(R\to+\infty\), the integral over the half circle tends to \(0\), because the
integrand is \(O(R^{-2})\). On the straight part we have \(w=\mathrm{i}t\) with \(t\) decreasing
from \(R\) to \(-R\), and \(w^2-\zeta^2=-(t^2+\zeta^2)\). Therefore
\begin{equation}\label{gprime}
 g'(\zeta)=\dfrac1\pi\int_{-\infty}^{+\infty}\dfrac{\zeta}{\zeta^2+t^2}g'(\mathrm{i}t)\,\mathrm{d}t
 =\dfrac1\pi\int_0^{+\infty}\delta'(t)\dfrac{\zeta}{\zeta^2+t^2}\,\mathrm{d}t .
\end{equation}
Here the second equality holds because the kernel is even in \(t\), whereas the
imaginary part of \(g'(\mathrm{i}t)\) is odd and its real part is even and equal to
\(\delta'(t)/2\). The value of the real part follows by differentiating
\(\operatorname{Im} g(\mathrm{i}t)=\delta(t)/2\).

We now integrate this formula. Fix \(z=|z|\mathrm{e}^{\mathrm{i}\theta}\in\mathbb{H}\). Since \(g(0)=0\), we have
\(g(z)=\int_0^1g'(uz)z\,\mathrm{d}u\). Inserting \eqref{gprime} with \(\zeta=uz\), we obtain
\begin{equation*}
 g(z)=\dfrac1\pi\int_0^1\int_0^{+\infty}\delta'(t)\dfrac{uz^2}{u^2z^2+t^2}\,\mathrm{d}t\,\mathrm{d}u .
\end{equation*}
The order of integration may be interchanged, because
\(|u^2z^2+t^2|\ge(u^2|z|^2+t^2)\cos\theta\) and \(0\le\delta'\le1\), so that the integral of
the absolute value of the integrand over \(u\) is at most
\(\log(1+|z|^2/t^2)/(2\cos\theta)\), which is integrable over \(t\). Finally,
\(\int_0^1 2uz^2/(u^2z^2+t^2)\,\mathrm{d}u=\lambda_t(z)\),
where the logarithm is the principal one, because \(1+u^2z^2/t^2\) does not meet
\((-\infty,0]\) for \(0\le u\le1\). This gives \eqref{poisson}.
\end{proof}

\subsection{The function \texorpdfstring{\(J\)}{J} as a product over its zeros}\label{sub:J}
The second factor in \eqref{fpg} is a power of \(J\). From the definition
\eqref{Jdef} we obtain a bound and a convexity property of \(J\), and from its
relation to a Bessel function a product formula, which exhibits its zeros.
\begin{proposition}[The function \(J\)]\label{prop:J}
The function \(J\) defined in \eqref{Jdef} has two properties.
\begin{enumerate}[label=\textup{(\alph*)},leftmargin=2.2em]
\item For real \(y\), the number \(J(\mathrm{i}y)\) is real and \(|J(\mathrm{i}y)|\le1\). On the real
axis, the function \(K\coloneqq\log J\) is even and convex with \(K(0)=0\), and hence
\(K\ge0\).
\item The zeros of \(J\) are simple, and they are the points \(\pm\mathrm{i}t_m\), \(m\ge1\),
with \(t_m\) defined by \eqref{tm}. Moreover, \(\sum_m t_m^{-2}<+\infty\) and
\begin{equation}\label{Jproduct}
 J(z)=\prod_{m\ge1}\biggl(1+\dfrac{z^2}{t_m^2}\biggr).
\end{equation}
\end{enumerate}
\end{proposition}
\begin{proof}
(a) Since \(\omega\) is an even probability density on
\([-1/2,1/2]\), the number
\(J(\mathrm{i}y)=\int_{-1/2}^{1/2}\cos(yt)\omega(t)\,\mathrm{d}t\) is real and at most \(1\) in absolute value. For
real \(x\) put \(m_j(x)\coloneqq\int_{-1/2}^{1/2}t^j\mathrm{e}^{xt}\omega(t)\,\mathrm{d}t\). Then \(K=\log m_0\), so that
\(K''=(m_2m_0-m_1^2)/m_0^2\), and this is nonnegative by the Cauchy--Schwarz
inequality. Since \(K\) is even and convex with \(K(0)=\log J(0)=0\), we have
\(K\ge K(0)=0\).

(b) We first identify \(J\) with a Bessel function. Put \(\mu\coloneqq n+1/2\), and let
\(J_\mu\) denote the Bessel function of the first kind. With the substitution
\(t=u/2\) in \eqref{Jdef}, Poisson's integral \cite[Equation~(10.9.4)]{DLMF} shows that
\(J(\mathrm{i}y)\) is a constant multiple of \(y^{-\mu}J_\mu(y/2)\), and the constant
is determined by \(J(0)=1\). This gives
\(J(\mathrm{i}y)=\Gamma(\mu+1)(y/4)^{-\mu}J_\mu(y/2)\).
Now the positive zeros \(j_{\mu,1}<j_{\mu,2}<\cdots\) of \(J_\mu\) are simple, and
\(\Gamma(\mu+1)(x/2)^{-\mu}J_\mu(x)=\prod_{m\ge1}\bigl(1-x^2/j_{\mu,m}^2\bigr)\)
\cite[\S10.21(i) and Equation~(10.21.15)]{DLMF}. With \(x=y/2\), this shows that
\(J(\mathrm{i}y)=\prod_{m\ge1}\bigl(1-y^2/(2j_{\mu,m})^2\bigr)\). For \(0<y<2j_{\mu,1}\) all
factors of this product lie in \((0,1)\) and the product is not zero, so that
\(\sum_mj_{\mu,m}^{-2}<+\infty\). Hence the product converges for all complex \(y\), and
with \(y=-\mathrm{i}z\) we obtain \(J(z)=\prod_{m\ge1}\bigl(1+z^2/(2j_{\mu,m})^2\bigr)\). In
particular, the zeros of \(J\) are simple, and they are the points \(\pm2\mathrm{i}j_{\mu,m}\).

It remains to show that \(2j_{\mu,m}=t_m\). To this end, we evaluate \(H(\mathrm{i}y)\) in two
ways. By \eqref{axisbounds} it equals \(1-\mathrm{e}^{\mathrm{i}\delta(y)}\), and by \eqref{Hdef}
it equals \(C(\mathrm{i}y)^M\mathrm{e}^{\mathrm{i}y/2}J(\mathrm{i}y)/P(\mathrm{i}y)\). For
\(y>0\) the factors in front of \(J(\mathrm{i}y)\) are not zero, and hence \(J(\mathrm{i}y)=0\) exactly
when \(\delta(y)\in2\pi\mathbb Z\), that is, at the points \(t_1<t_2<\cdots\) of \eqref{tm}.
\end{proof}

\subsection{Proof of Proposition~\ref{prop:structure} (Half-plane representation)}\label{sub:structureproof}
We first define \(F_p\), then prove the formulas \eqref{structure}, and finally
derive the consequences (F1) to (F4). By Proposition~\ref{prop:J}(b), we have
\(\sum_mt_m^{-2}<+\infty\). We define
\begin{equation}\label{Gdef}
 \begin{gathered}
 \log J(z)\coloneqq\sum_{m\ge1}\lambda_{t_m}(z)=\sum_{m\ge1}\log\biggl(1+\dfrac{z^2}{t_m^2}\biggr),\\
 F_p(z)\coloneqq\dfrac z2+(p+1)g(z)+p\log J(z),
 \end{gathered}
\end{equation}
where the logarithms in the sum are principal. The series converges locally
uniformly on \(\mathbb{H}\), where no term \(1+z^2/t_m^2\) meets \((-\infty,0]\), and also on the
disc \(|z|<t_1\), where every term has positive real part. By \eqref{Jproduct}, its
exponential is \(J(z)\), and on the real axis its sum is \(K\). Hence \(F_p\) is
analytic on \(\mathbb{H}\) and extends analytically to a neighbourhood of \(0\), with
\(F_p(0)=0\), and \eqref{fpg} reads \(f_p=C^pz^{pM}\mathrm{e}^{F_p}\), which is \eqref{Fp}. For
\(p=0\) we have \(F_0=z/2+g=z-\log P\).

We turn to the formulas. By Proposition~\ref{prop:poisson}, the term \((p+1)g(z)\) in
\eqref{Gdef} is the integral in \eqref{Fformula}, and the term \(p\log J(z)\) is the
sum in \eqref{Fformula}. This proves \eqref{Fformula}, which is the first formula
in \eqref{structure}. The second formula follows by differentiation under the
integral, because the derivative of \(\lambda_t(z)\) with respect to \(z\), multiplied by
\(z\), is \(2z^2/(z^2+t^2)\).

To prove (F1), we take imaginary parts in the second formula of
\eqref{structure}. For \(z\) in the open first quadrant, we have \(\operatorname{Im} z^2>0\) and
therefore \(\operatorname{Im}\bigl(z^2/(z^2+t^2)\bigr)=t^2\operatorname{Im}(z^2)/|z^2+t^2|^2>0\).
Since \(\nu_p\) is positive, the integral has a nonnegative imaginary part, and
\(z/2\) contributes \((\operatorname{Im}z)/2\).

We next prove (F2). For \(x>0\) both formulas in \eqref{structure} are real.
In the second one, the term \(x/2\) has the derivative \(1/2\), and each
integrand \(2x^2/(x^2+t^2)\) increases with \(x\). Hence \(xF_p'(x)\) is strictly
increasing with a derivative of at least \(1/2\), and it tends to \(+\infty\). It tends
to \(0\) as \(x\to0\) because \(F_p\) is analytic at \(0\).

For (F3), the first formula in \eqref{structure} gives
\(F_p(x)/x^2=1/(2x)+\int_0^{+\infty} x^{-2}\lambda_t(x)\,\mathrm{d}\nu_p(t)\). Here the first term is strictly
decreasing, and so is each integrand, which equals \(t^{-2}u^{-1}\log(1+u)\) with
\(u\coloneqq x^2/t^2\), because \(u\mapsto u^{-1}\log(1+u)\) is decreasing.

It remains to prove (F4). Let \(y>0\) with \(y\notin\{t_m\}\). We treat the three terms
of \(F_p\) in \eqref{Gdef} in turn. The functions \(z/2\) and \(g\) are analytic near
\(\mathrm{i}y\), and their imaginary parts at \(\mathrm{i}y\) are \(y/2\) and
\(\delta(y)/2\). The function \(\log J\) continues analytically
from \(\mathbb{H}\) to a neighbourhood of \(\mathrm{i}y\), because \(J\) is analytic and nonzero
there. To find its imaginary part at \(\mathrm{i}y\), we split the series. On the one
hand, the terms with \(t_m>2y\) form a series that converges uniformly near \(\mathrm{i}y\)
to a function which is real at \(\mathrm{i}y\). On the other hand, each of the
finitely many other terms is continuous up to \(\mathrm{i}y\) from \(\mathbb{H}\), and the argument
of \(1+z^2/t_m^2\) tends to \(\pi\) if \(t_m<y\) and to \(0\) if \(t_m>y\). By \eqref{tm},
the number of \(t_m\) below \(y\) is \(\lfloor\delta(y)/2\pi\rfloor\). Hence the imaginary part
of \(\log J\) tends to \(\pi\lfloor\delta(y)/2\pi\rfloor\), and adding the three
contributions we obtain \eqref{boundaryphase}. This completes the proof of
Proposition~\ref{prop:structure}.

\subsection{The functions \texorpdfstring{\(g\)}{g} and \texorpdfstring{\(K\)}{K} on the positive axis: proofs of Lemmas~\ref{lem:convex} and~\ref{lem:comparison}}\label{sub:positiveaxis}
On the positive axis, \eqref{Gdef} reads \(F_p=x/2+(p+1)g+pK\) with
\(K=\log J\) as in Proposition~\ref{prop:J}(a). We derive the properties of \(g\) and
\(K\) from which both lemmas follow.

We begin with \(g\). By Lemma~\ref{lem:axis}(ii) and (iii), we have
\(\delta'(0)=0\), and \(\delta'\) is increasing, so that \(\delta''\ge0\) and
\(\delta'(t)=\int_0^t\delta''(s)\,\mathrm{d}s\). We insert this into \eqref{poisson} at \(z=x\) and
change the order of integration, which gives
\begin{equation}\label{gdouble}
 g(x)=\dfrac1{2\pi}\int_0^{+\infty}\delta''(s)\mathcal L(x,s)\,\mathrm{d}s,\quad\text{where}\quad
 \mathcal L(x,s)\coloneqq\int_s^{+\infty}\log\biggl(1+\dfrac{x^2}{t^2}\biggr)\,\mathrm{d}t .
\end{equation}
This formula has two consequences. First, \(g\) is positive and strictly
convex on \((0,+\infty)\), because \(\mathcal L>0\) and the derivative of \(\mathcal L(x,s)\)
with respect to \(x\) is \(\int_s^{+\infty}2x/(x^2+t^2)\,\mathrm{d}t=2\arctan(x/s)\), which
increases strictly with \(x\). Second, we have the bound
\begin{equation}\label{gbound}
 g(x)\ge\dfrac5{4\pi}\delta(x)\quad(x>0).
\end{equation}
To prove it, we substitute \(t=xu\) in \eqref{gdouble}, which gives
\(\mathcal L(x,s)=xL(s/x)\) with
\begin{equation*}
 L(v)\coloneqq\int_v^{+\infty}\log(1+u^{-2})\,\mathrm{d}u=\pi-2\arctan v-v\log(1+v^{-2}).
\end{equation*}
We claim that \(L(v)\ge(5/2)({1-v})\) for \(0\le v\le1\).
To prove this, let \(\Delta(v)\coloneqq L(v)-(5/2)({1-v})\). Since \(L'(v)=-\log(1+v^{-2})\), the
derivative \(\Delta'(v)=5/2-\log(1+v^{-2})\) is negative for \(v<v_0\) and positive
for \(v>v_0\), where \(v_0\coloneqq(\mathrm{e}^{5/2}-1)^{-1/2}\). Hence \(\Delta\) is smallest at
\(v_0\), and since \(\log(1+v_0^{-2})=5/2\), its value there is
\(\Delta(v_0)=\pi-5/2-2\arctan v_0=0.0604\ldots>0\).
Since \(\mathcal L>0\) and \(\delta''\ge0\), we may restrict the integral
in \eqref{gdouble} to \(0\le s\le x\), and the claim gives
\begin{equation*}
 g(x)\ge\dfrac{x}{2\pi}\int_0^x\delta''(s)\dfrac52\Bigl(1-\dfrac sx\Bigr)\,\mathrm{d}s
 =\dfrac5{4\pi}\int_0^x(x-s)\delta''(s)\,\mathrm{d}s=\dfrac5{4\pi}\delta(x).
\end{equation*}
In the last step we integrated by parts and used \(\delta(0)=\delta'(0)=0\).

We now turn to \(K\). We show that, for \(n\ge7\),
\begin{equation}\label{Kbound}
 K(x)\ge\dfrac14\delta(x)\quad(x>0).
\end{equation}
Since \(K(0)=\delta(0)=0\), it suffices to prove that \(4K'(x)>\delta'(x)\) for \(x>0\). Let
\(\chi\coloneqq K'=J'/J\) and \(N\coloneqq2n+3\). We use two properties of \(\chi\).

The first property is a differential equation, which comes from the integral
\eqref{Jdef}. We claim that \(xJ''+2(n+1)J'-xJ/4=0\). Indeed, if \(c\)
denotes the normalizing constant of \(\omega\), then \eqref{Jdef} gives
\(J''(x)-J(x)/4=-c\int_{-1/2}^{1/2}(1/4-t^2)^{n+1}\mathrm{e}^{xt}\,\mathrm{d}t\). We multiply
by \(x\) and integrate by parts, where the boundary terms vanish. Since the
derivative of \((1/4-t^2)^{n+1}\) is \(-2(n+1)t(1/4-t^2)^n\), the result is
\(x(J''-J/4)=-2(n+1)\int_{-1/2}^{1/2}t\mathrm{e}^{xt}\omega(t)\,\mathrm{d}t=-2(n+1)J'\).
Dividing the differential equation by \(xJ\) and using \(J''/J=\chi'+\chi^2\), we obtain
\begin{equation}\label{riccati}
 \chi'=\dfrac14-\dfrac{(N-1)\chi}{x}-\chi^2\quad(x>0).
\end{equation}
The second property comes from the product \eqref{Jproduct}. On the positive axis
we have \(K=\sum_m\lambda_{t_m}\), and differentiating term by term gives
\(\chi(x)/x=\sum_{m\ge1}2/(x^2+t_m^2)\). This function is positive and strictly
decreasing, so that \(\chi'<\chi/x\). Inserting this into \eqref{riccati}, we obtain
\(\chi^2+N\chi/x>1/4\), and solving this quadratic inequality for \(\chi>0\)
gives
\begin{equation}\label{amos}
 K'(x)>\dfrac{\sqrt{N^2+x^2}-N}{2x}=\dfrac{x}{2(N+\sqrt{N^2+x^2})}\quad(x>0).
\end{equation}
In terms of the modified Bessel functions \(I_\mu\), with \(\mu=n+1/2\), we have
\(K'(x)=I_{\mu+1}(x/2)/\bigl(2I_\mu(x/2)\bigr)\), and bounds of the
form \eqref{amos} for such ratios go back to Amos \cite{Amos}.

It remains to compare the right side of \eqref{amos} with \(\delta'\). First,
\(\sqrt{N^2+x^2}\le x+N^2/(2x)\), as one sees by squaring, and hence
\(x(N+\sqrt{N^2+x^2})\le x^2+Nx+N^2/2\). Second, we have
\(x^2+Nx+N^2/2\le2x^2+4n(n+1)\) for all real \(x\),
because the difference of the two sides is the quadratic
\(x^2-Nx+4n(n+1)-N^2/2\), whose discriminant
\(3N^2-16n(n+1)=-(4n^2-20n-27)\) is negative for \(n\ge7\). Therefore, by
\eqref{amos} and Lemma~\ref{lem:axis}(iii),
\begin{equation*}
 4K'(x)>\dfrac{2x^2}{x(N+\sqrt{N^2+x^2})}\ge\dfrac{x^2}{x^2+2n(n+1)}\ge\delta'(x),
\end{equation*}
which proves \eqref{Kbound}.

\begin{proof}[Proof of Lemma~\ref{lem:convex}]
On the positive axis \(F_p=x/2+(p+1)g+pK\), where \(g\) is strictly convex and
\(K\) is convex by Proposition~\ref{prop:J}(a). Hence \(F_p\) is strictly convex, and
since \(F_p(0)=0\), the slope \(F_p(x)/x\) of the chord from \(0\) to \(x\) increases
with \(x\). Finally, \(g\ge0\) and \(K\ge0\) give \(F_p\ge x/2+g=F_0\ge x/2\).
\end{proof}

\begin{proof}[Proof of Lemma~\ref{lem:comparison}]
Let \(n\ge7\) and \(x>0\). By \eqref{gbound} and \eqref{Kbound},
\begin{equation*}
 F_p(x)=\dfrac x2+(p+1)g(x)+pK(x)\ge\dfrac x2+\biggl(\dfrac{5(p+1)}{4\pi}+\dfrac p4\biggr)\delta(x).
\end{equation*}
We have to compare the right side with \(x/\pi+({2p+1})\delta(x)/\pi\). Here
\(1/2>1/\pi\), and
\(5(p+1)/(4\pi)+p/4-(2p+1)/\pi=\bigl((\pi-3)p+1\bigr)/(4\pi)>0\).
Since \(x>0\) and \(\delta(x)>0\), this proves \eqref{comparison}.
\end{proof}

\section{The polynomials \texorpdfstring{\(P_n\)}{Pn} and \texorpdfstring{\(Q_n\)}{Qn}: Pad\'e error, phase and zeros}\label{sec:algebra}
It remains to prove the three classical properties of \(P\) and \(Q\) that were
used above, namely Proposition~\ref{prop:closedform} on the Pad\'e error,
Lemma~\ref{lem:stable} on the zeros, and Lemma~\ref{lem:axis} on the imaginary
axis. The first is a form of the classical integral for the error of the Pad\'e
approximants of the exponential function, and the other two follow from the fact
that \(P_n\) is, up to elementary factors, a Bessel function of half-integer order. Unless oddness is assumed, the statements of this section hold
for every \(n\ge1\).

\subsection{The classical error integral and the proof of Proposition~\ref{prop:closedform} (Pad\'e error)}
Both sides of \eqref{closedform} are entire functions of \(z\), and so it suffices
to prove it for \(z=x>0\). The Pad\'e approximants of the exponential function are
treated in \cite[\S75]{Perron}. For \(\mu=\nu=n\), the numerator \(P_{\mu,\nu}\) and
the denominator \(Q_{\mu,\nu}\) given in Equations~(5) and~(6) of that section are the
polynomials \(P_n\) and \(Q_n\) of \eqref{definition}, and the integral formula for
the error on page~436 of \cite{Perron} becomes
\begin{equation*}
 \mathrm{e}^xQ_n(x)-P_n(x)=\dfrac{(-1)^nx^{2n+1}}{(2n)!}\int_0^1\mathrm{e}^{xs}s^n(1-s)^n\,\mathrm{d}s .
\end{equation*}
We substitute \(s=1/2+t\) with \(|t|\le1/2\), so that \(s^n(1-s)^n=(1/4-t^2)^n\) and
\(\mathrm{e}^{xs}=\mathrm{e}^{x/2}\mathrm{e}^{xt}\). This gives
\begin{equation*}
 P_n(x)-\mathrm{e}^xQ_n(x)=\dfrac{(-1)^{n+1}x^{2n+1}\mathrm{e}^{x/2}}{(2n)!}
 \int_{-1/2}^{1/2}\mathrm{e}^{xt}\Bigl(\dfrac14-t^2\Bigr)^n\,\mathrm{d}t .
\end{equation*}
By \eqref{Jdef}, the integral equals \(J(x)\) times
\(\int_{-1/2}^{1/2}(1/4-t^2)^n\,\mathrm{d}t=\int_0^1v^n(1-v)^n\,\mathrm{d}v=(n!)^2/({2n+1})!\),
and \((n!)^2/\bigl((2n)!\,(2n+1)!\bigr)=\eta^2/M=C\). This proves
Proposition~\ref{prop:closedform}.

\subsection{A Wronskian identity and the derivative of the phase}
The derivative of the phase \(\delta\) is obtained from the following identity.
\begin{lemma}[Wronskian identity]\label{lem:wronskian}
For every \(n\ge1\),
\begin{equation}\label{wronskian}
 \begin{gathered}
 P_n'Q_n-P_nQ_n'-P_nQ_n=(-1)^{n+1}\eta^2z^{2n},\\
 \text{and consequently}\quad
 \dfrac{\mathrm{d}}{\mathrm{d}z}\,\dfrac{\mathrm{e}^zQ_n(z)}{P_n(z)}=\dfrac{(-1)^n\eta^2z^{2n}\mathrm{e}^z}{P_n(z)^2}.
 \end{gathered}
\end{equation}
In particular, if \(n\) is even, then \(Q_n\) has no positive zero.
\end{lemma}
\begin{proof}
Let \(W\) denote the left side of the first identity. Differentiating the quotient
gives \(\bigl(\mathrm{e}^zQ_n/P_n\bigr)'=-\mathrm{e}^zW/P_n^2\), so that the two assertions are
equivalent, and we have to show that \(W=(-1)^{n+1}\eta^2z^{2n}\). By
Proposition~\ref{prop:closedform}, we have \(\mathrm{e}^zQ_n/P_n=1+O(z^{2n+1})\). Hence the
derivative of this quotient is \(O(z^{2n})\), and therefore \(W=O(z^{2n})\). On the
other hand, \(W\) is a polynomial of degree at most \(2n\), and only the product
\(P_nQ_n\) contributes to its coefficient of \(z^{2n}\). Since the leading coefficients
of \(P_n\) and \(Q_n\) are \(\eta\) and \((-1)^n\eta\), this coefficient is \((-1)^{n+1}\eta^2\).
Finally, for even \(n\) the second identity shows that \(\mathrm{e}^xQ_n(x)/P_n(x)\) is
nondecreasing on \([0,+\infty)\). Since its value at \(0\) is \(1\) and \(P_n(x)>0\), it
follows that \(Q_n(x)>0\) for all \(x\ge0\).
\end{proof}

\begin{proof}[Proof of Lemma~\ref{lem:axis}\textup{(ii)}]
We have to show that \(\delta'(y)=\eta^2y^{2n}/A(y)^2\), and to this end
we differentiate both sides of \eqref{delta-def} with respect to \(y\). On the
left, the second identity in \eqref{wronskian} with \(z=\mathrm{i}y\) gives the derivative
\(\mathrm{i}\eta^2y^{2n}\mathrm{e}^{\mathrm{i}y}/P(\mathrm{i}y)^2\), because \((-1)^n(\mathrm{i}y)^{2n}=y^{2n}\).
On the right, the derivative is
\(\mathrm{i}\delta'(y)\mathrm{e}^{\mathrm{i}\delta(y)}=\mathrm{i}\delta'(y)\mathrm{e}^{\mathrm{i}y}Q(\mathrm{i}y)/P(\mathrm{i}y)\). Comparing the two
expressions, we obtain \(\delta'(y)=\eta^2y^{2n}/\bigl(P(\mathrm{i}y)Q(\mathrm{i}y)\bigr)\), and
\(P(\mathrm{i}y)Q(\mathrm{i}y)=|P(\mathrm{i}y)|^2=A(y)^2\).
\end{proof}

\subsection{The link with Bessel functions: the zeros and the modulus on the imaginary axis}
By \eqref{definition}, we have \(c(n,n-k)=(n+k)!\,\eta/\bigl(k!\,(n-k)!\bigr)\), and therefore
\begin{equation}\label{reverse}
 P_n(z)=\eta z^n\sum_{k=0}^n\dfrac{(n+k)!}{k!\,(n-k)!}z^{-k}.
\end{equation}
Up to elementary factors, this finite sum is the modified spherical Bessel
function \(\mathsf{k}_n\). By \cite[Equations~(10.49.1) and~(10.49.12)]{DLMF}, we have
\begin{equation*}
 \mathsf{k}_n(w)=\dfrac\pi2\mathrm{e}^{-w}\sum_{k=0}^n\dfrac{(n+k)!}{2^kk!\,(n-k)!}w^{-k-1},
\end{equation*}
and with \(w=z/2\) a comparison with \eqref{reverse} gives
\begin{equation}\label{bessel}
 P_n(z)=\dfrac\eta\pi z^{n+1}\mathrm{e}^{z/2}\mathsf{k}_n\Bigl(\dfrac z2\Bigr)\quad(z\ne0).
\end{equation}

\begin{proof}[Proof of Lemma~\ref{lem:stable}]
We have to show that \(P_n(z)\ne0\) for \(\operatorname{Re} z\ge0\). By \cite[Equation~(10.47.9)]{DLMF},
\(\mathsf{k}_n(w)=\sqrt{\pi/(2w)}\,K_{n+1/2}(w)\), and for real \(\nu\) the modified Bessel
function \(K_\nu\) has no zeros in the sector \(|\arg w|\le\pi/2\)
\cite[\S10.42]{DLMF}. Hence \eqref{bessel} shows that \(P_n(z)\ne0\) for all \(z\ne0\)
with \(\operatorname{Re} z\ge0\), and \(P_n(0)=1\).
\end{proof}

\begin{proof}[Proof of Lemma~\ref{lem:axis}\textup{(i)} and \textup{(iii)}]
Let \(n\ge3\) be odd and \(y>0\). Both parts follow from an explicit formula for
\(A(y)^2=P(\mathrm{i}y)P(-\mathrm{i}y)\). By \eqref{bessel}, this product equals
\((\eta^2/\pi^2)y^{2n+2}\mathsf{k}_n(\mathrm{i}y/2)\mathsf{k}_n(-\mathrm{i}y/2)\).
For \(x>0\), the product \(\mathsf{k}_n(\mathrm{i}x)\mathsf{k}_n(-\mathrm{i}x)\) is \(\pi^2/4\) times
the sum of squares \(\mathsf{j}_n^2(x)+\mathsf{y}_n^2(x)\) of the spherical Bessel
functions \cite[Equations~(10.47.10) and~(10.47.13)]{DLMF}. By
\cite[Equations~(10.49.17) and~(10.49.18)]{DLMF}, this sum equals
\begin{equation*}
 \sum_{k=0}^n\dfrac{(2k)!\,(n+k)!}{2^{2k}(k!)^2(n-k)!}x^{-2k-2}.
\end{equation*}
With \(x=y/2\) we obtain
\begin{equation}\label{Asquared}
 A(y)^2=\eta^2\sum_{k=0}^n\dfrac{(2k)!\,(n+k)!}{(k!)^2(n-k)!}y^{2(n-k)} .
\end{equation}
All coefficients in \eqref{Asquared} are positive, and the terms with
\(k=n\), \(n-1\), \(1\) and \(0\) are \(1\), \(y^2/\bigl(4(2n-1)\bigr)\),
\(2n(n+1)\eta^2y^{2n-2}\) and \(\eta^2y^{2n}\). Keeping only the first two of these
terms, we obtain (i).

For (iii), we divide \eqref{Asquared} by \(\eta^2y^{2n}\) and use (ii), which gives
\begin{equation*}
 \dfrac1{\delta'(y)}=1+\dfrac{2n(n+1)}{y^2}
 +\sum_{k=2}^n\dfrac{(2k)!\,(n+k)!}{(k!)^2(n-k)!}y^{-2k}.
\end{equation*}
For \(y>0\) the right side is larger than \(1\), strictly decreasing in \(y\), and it
tends to \(1\) as \(y\to+\infty\). Hence \(0<\delta'(y)<1\), the function \(\delta'\) is strictly
increasing, and \(\delta'(y)\to1\). Moreover, the right side is at least
\(1+2n(n+1)/y^2\), which is the last inequality in (iii). The other two
inequalities follow by integration. Since \(\delta(0)=0\) and \(0<\delta'<1\), we have
\(0<\delta(y)<y\), and since \(A\ge1\), part (ii) gives \(\delta'(y)\le\eta^2y^{2n}\) and hence
\(\delta(y)\le\eta^2y^{2n+1}/(2n+1)=Cy^M\).
\end{proof}

\appendix
\section{Proofs of the three estimates of Section~\ref{sec:final}}\label{app:proofs}
In the following proofs, each statement is repeated before it is proved.

\begin{proof}[Proof of Lemma~\ref{lem:tau}]
We have to show that \((4n/\mathrm{e})\mathrm{e}^{1/M}<\tau<M\).
Since \(\tau^M=1/C=M/\eta^2\), we have \(M\log\tau=2\log(1/\eta)+\log M\), where
\(1/\eta=(2n)!/n!=\prod_{j=n+1}^{2n}j\). For the lower bound we use that
\(\log j\ge\int_{j-1/2}^{j+1/2}\log t\,\mathrm{d}t\), by the concavity of the logarithm. Summing
over \(j=n+1,\dots,2n\) and using the primitive \(t\log t-t\), we obtain
\begin{equation*}
 \log\dfrac1\eta\ge\int_{n+1/2}^{2n+1/2}\log t\,\mathrm{d}t
 =n\log\dfrac{(2n+1/2)^2}{\mathrm{e}(n+1/2)}+\dfrac12\log\dfrac{2n+1/2}{n+1/2}
 >n\log\dfrac{4n}{\mathrm{e}}+\dfrac12\log\dfrac{2n+1/2}{n+1/2},
\end{equation*}
where the last step uses \((2n+1/2)^2>4n(n+1/2)\). Since
\((2n+1/2)M/(n+1/2)=4n+1\), it follows that
\(M\log\tau>2n\log(4n/\mathrm{e})+\log(4n+1)>M\log(4n/\mathrm{e})+1\), which is the lower
bound. For the upper bound, each of the \(n\) factors of \(1/\eta\) is at most \(2n\), and
\(2n<M\), so that \(\tau^M=M/\eta^2<M^{2n+1}=M^M\).
\end{proof}

\begin{proof}[Proof of Lemma~\ref{lem:remainder}]
(a) Let \(r=sM-k\ge1\). We have to show that
\(|R_k|\le(\tau^{-k}/\pi)2^{r/M}(1/r+1/k)\).
Here \(k<sM\), so that \(d_k=0\) and \(R_k\) is the integral in \eqref{Rk}. By
\eqref{axisbounds}, its integrand is at most \(\min(Cy^M,2)^sy^{-k-1}\) in absolute
value. The two bounds \(Cy^M\) and \(2\) coincide at \(y_*\coloneqq(2/C)^{1/M}=2^{1/M}\tau\). Using
the first for \(y<y_*\) and the second for \(y>y_*\), and \(sM-k=r\), we obtain
\begin{equation*}
 \pi|R_k|\le\int_0^{y_*}C^sy^{r-1}\,\mathrm{d}y+\int_{y_*}^{+\infty}2^sy^{-k-1}\,\mathrm{d}y
 =\dfrac{C^sy_*^r}r+\dfrac{2^sy_*^{-k}}k .
\end{equation*}
Now \(C^sy_*^r=(Cy_*^M)^sy_*^{-k}=2^sy_*^{-k}\), and
\(2^sy_*^{-k}=2^{s-k/M}\tau^{-k}=2^{r/M}\tau^{-k}\), as asserted.

(b) Let \(r=0\) and \(\tau\ge2\). We have to show that
\(R_k\ge(\tau^{-k}/\pi)(\pi/2-c_n)\) with
\(c_n=1+\log(\tau/2)+4/\tau^2+(2+\log2)/M\).
Now \(k=sM\) and \(d_k=C^s=\tau^{-k}\). We put
\(\xi(y)\coloneqq H(\mathrm{i}y)/\bigl(C(\mathrm{i}y)^M\bigr)\) and \(B\coloneqq1/Q\). Since \(k=sM\), the integrand in
\eqref{Rk} is then \(C^sy^{-1}\operatorname{Im}\bigl(B(\mathrm{i}y)\xi(y)^s\bigr)\), and we prove that
\begin{equation}\label{xiintegral}
 \int_0^{+\infty}\bigl|\operatorname{Im}\bigl(B(\mathrm{i}y)\xi(y)^s\bigr)\bigr|\,\dfrac{\mathrm{d}y}y\le c_n .
\end{equation}
This suffices, because then
\(R_k\ge d_k/2-C^sc_n/\pi=(\tau^{-k}/\pi)(\pi/2-c_n)\).
The proof of \eqref{xiintegral} uses three facts about \(\xi\) and \(B\) for \(y>0\).

The first fact is that \(|\xi|\le1/A<1\) and \(|\xi|\le2/(Cy^M)\). By \eqref{Hdef}, we
have \(\xi(y)=\mathrm{e}^{\mathrm{i}y/2}J(\mathrm{i}y)/P(\mathrm{i}y)\). Here \(|J(\mathrm{i}y)|\le1\) by
Proposition~\ref{prop:J}(a), and \(|P(\mathrm{i}y)|=A(y)>1\)
by Lemma~\ref{lem:axis}(i). This gives the first bound, and the second follows from
\(|H(\mathrm{i}y)|\le2\).

The second fact is that \(0\le\operatorname{Im}\xi\le Cy^M/2\). Since \(n\) is odd, the number \(M=2n+1\)
leaves the remainder \(3\) on division by \(4\), so that \(\mathrm{i}^M=-\mathrm{i}\) and
\(\xi=\mathrm{i}H(\mathrm{i}y)/(Cy^M)\). Now \(H(\mathrm{i}y)=1-\mathrm{e}^{\mathrm{i}\delta}\) has the real part
\(1-\cos\delta=|H(\mathrm{i}y)|^2/2\), and therefore
\(\operatorname{Im}\xi=|H(\mathrm{i}y)|^2/(2Cy^M)\le Cy^M/2\) by \eqref{axisbounds}.

The third fact is that \(|B(\mathrm{i}y)|\le1\) and \(|\operatorname{Im} B(\mathrm{i}y)|\le\min(1,y/2)\). Let
\(\varphi\coloneqq y-\delta(y)=2\operatorname{Im}\log P(\mathrm{i}y)\). Then \(P(\mathrm{i}y)=A\mathrm{e}^{\mathrm{i}\varphi/2}\), and hence
\(Q(\mathrm{i}y)=\overline{P(\mathrm{i}y)}=A\mathrm{e}^{-\mathrm{i}\varphi/2}\) and
\(\operatorname{Im} B(\mathrm{i}y)=\sin(\varphi/2)/A\). The claim follows from \(A\ge1\) and \(0<\varphi<y\).

With these facts we estimate the integral in \eqref{xiintegral} separately on
\([\tau,+\infty)\) and on \((0,\tau)\). For \(y\ge\tau\), the first and the third fact give
\(|\operatorname{Im}(B\xi^s)|\le|\xi|^s\le|\xi|\le\min(1,2\tau^M/y^M)\),
where we used \(C\tau^M=1\). The two bounds in the minimum coincide at
\(y=2^{1/M}\tau\), and so
\begin{equation*}
 \int_\tau^{+\infty}\min\biggl(1,\dfrac{2\tau^M}{y^M}\biggr)\,\dfrac{\mathrm{d}y}y
 =\int_\tau^{2^{1/M}\tau}\dfrac{\mathrm{d}y}y+\int_{2^{1/M}\tau}^{+\infty}\dfrac{2\tau^M}{y^{M+1}}\,\mathrm{d}y
 =\dfrac{\log2}M+\dfrac1M .
\end{equation*}
For \(y<\tau\), we split \(B\) and \(\xi^s\) into real and imaginary parts,
which gives \(|\operatorname{Im}(B\xi^s)|\le|\operatorname{Im} B|+|\operatorname{Im}\xi^s|\).
The first term is at most \(\min(1,y/2)\) by the third fact. For the second term we
show that, with \(v\coloneqq1/\bigl(4(2n-1)\bigr)\),
\begin{equation*}
 |\operatorname{Im}\xi^s|\le s|\xi|^{s-1}\operatorname{Im}\xi\le\dfrac{\operatorname{Im}\xi}{1-|\xi|}
 \le\dfrac{Cy^M}2\cdot\dfrac{2(1+vy^2)}{vy^2}=C\biggl(\dfrac{y^{M-2}}{v}+y^M\biggr).
\end{equation*}
The first inequality follows from the factorization
\(\xi^s-\bar\xi^s=(\xi-\bar\xi)\sum_{j=0}^{s-1}\xi^j\bar\xi^{s-1-j}\), whose sum has \(s\) terms
of modulus \(|\xi|^{s-1}\). The second follows from
\(s|\xi|^{s-1}\le\sum_{j=0}^{s-1}|\xi|^j\le1/(1-|\xi|)\). For the third we use the second
fact in the numerator. In the denominator, the first fact and
Lemma~\ref{lem:axis}(i) give \(|\xi|\le A^{-1}\le w\coloneqq(1+vy^2)^{-1/2}\), and since
\(0<w\le1\) we have \(1-w\ge(1-w^2)/2=vy^2/\bigl(2(1+vy^2)\bigr)\).
It remains to integrate the two bounds. Since \(\tau\ge2\), \(C\tau^M=1\) and
\(v(M-2)=1/4\), we have
\begin{equation*}
 \int_0^\tau\min\Bigl(\dfrac y2,1\Bigr)\,\dfrac{\mathrm{d}y}y=1+\log\dfrac\tau2,\quad
 \int_0^\tau C\biggl(\dfrac{y^{M-2}}{v}+y^M\biggr)\,\dfrac{\mathrm{d}y}y=\dfrac4{\tau^2}+\dfrac1M .
\end{equation*}
Adding the contributions of the two ranges, we find that the integral in
\eqref{xiintegral} is at most
\((1+\log2)/M+1+\log(\tau/2)+4/\tau^2+1/M=c_n\).
\end{proof}

\begin{proof}[Proof of Lemma~\ref{lem:last}]
Recall that \(\Lambda(t)=\inf_{x>0}\bigl(F_0(x)-t\log(x/\tau)\bigr)\) for \(t>0\).

(a) We have to show that \(I_{s-1}\ge\tau^{-k}\mathrm{e}^{\Lambda(\ell)}/(2\pi\sqrt\ell)\) with
\(\ell=\ell_{s-1}\). We apply Proposition~\ref{prop:local} with \(p=s-1\), so that \(F=F_{s-1}\)
and \(k=(s-1)M+\ell\). For \(x>0\) we have \(F(x)\ge F_0(x)\) by Lemma~\ref{lem:convex}, and
\(\log C=-M\log\tau\). Hence \eqref{Phi} gives
\begin{equation*}
 \Phi(x)\ge F_0(x)-\ell\log x-(s-1)M\log\tau=F_0(x)-\ell\log\dfrac x\tau-k\log\tau
 \ge\Lambda(\ell)-k\log\tau .
\end{equation*}
With \(x=x_{s-1}\), the second inequality in \eqref{descent} gives the claim.

(b) We have to show that \(\Lambda\) is concave and that
\(\Lambda(t)\ge t\log\bigl(\mathrm{e}\tau/(2t)\bigr)\). For each fixed \(x>0\), the expression in the
definition of \(\Lambda\) is an affine function of \(t\). Hence \(\Lambda\) is an infimum of
affine functions, and such a function is concave. For the lower bound we use that \(F_0(x)\ge x/2\) by
Lemma~\ref{lem:convex}, so that
\(F_0(x)-t\log(x/\tau)\ge x/2-t\log(x/\tau)\).
As a function of \(x\), the right side has its minimum at \(x=2t\), where its value is
\(t-t\log(2t/\tau)=t\log\bigl(\mathrm{e}\tau/(2t)\bigr)\).

(c) Let \(n\ge7\). We have to show that \(\Lambda(M)>0.35n+1\). By the definition of
\(\Lambda\), it suffices to prove that \(F_0(x)-M\log(x/\tau)>0.354n+1\) for all \(x>0\),
where \(F_0(x)=x-\log P(x)\). We first show that
\(P(x)\le\bigl(1+x/(4n)\bigr)^{2n}\) for \(x>0\).
For this it suffices that \(c(n,j)\le\binom{2n}{j}(4n)^{-j}\) for \(0\le j\le n\).
Both sides are equal to \(1\) for \(j=0\), and passing from \(j\) to \(j+1\)
multiplies them by \((n-j)/\bigl((2n-j)(j+1)\bigr)\) and \((2n-j)/\bigl(4n(j+1)\bigr)\),
respectively, where the first factor is the smaller one, because
\(4n(n-j)\le(2n-j)^2\). Consequently
\(F_0(x)\ge x-2n\log\bigl(1+x/(4n)\bigr)\).
Next, Lemma~\ref{lem:tau} gives \(M\log\tau>M\log(4n/\mathrm{e})+1\), and hence
\(M\log(x/\tau)<M\log\bigl(\mathrm{e}x/(4n)\bigr)-1\).
We now put \(x=nu\) and \(\lambda\coloneqq M/n\). Then the two bounds combine to
\begin{equation*}
 F_0(x)-M\log\dfrac x\tau>n\psi_\lambda(u)+1,\quad
 \psi_\lambda(u)\coloneqq u-2\log\Bigl(1+\dfrac u4\Bigr)-\lambda\log\dfrac{\mathrm{e}u}4 ,
\end{equation*}
and it remains to show that \(\psi_\lambda(u)\ge0.354\) for all \(u>0\). For \(n\ge7\) we have
\(2<\lambda\le15/7\). If \(u\le4/\mathrm{e}\), then
\(\psi_\lambda'(u)=1-2/(4+u)-\lambda/u<1-\mathrm{e}\lambda/4<0\),
so that \(\psi_\lambda\) is decreasing on this range, and
\(\psi_\lambda(u)\ge\psi_\lambda(4/\mathrm{e})=4/\mathrm{e}-2\log(1+1/\mathrm{e})=0.8449\ldots\,\).
If \(u\ge4/\mathrm{e}\), then the last logarithm in \(\psi_\lambda(u)\) is nonnegative, and since
\(\lambda\le15/7\) we have \(\psi_\lambda(u)\ge\psi_{15/7}(u)\). Now
\(\psi_{15/7}'(u)=(7u^2-u-60)/\bigl(7u(4+u)\bigr)\),
and the numerator has the roots \(3\) and \(-20/7\). Hence \(\psi_{15/7}\) has its
minimum on \((0,+\infty)\) at \(u=3\), where its value is
\(3-2\log(7/4)-(15/7)\log(3\mathrm{e}/4)=0.3543\ldots\,\).
In both ranges \(\psi_\lambda(u)\ge0.354\), and (c) follows.
\end{proof}

\section*{Acknowledgment}
The authors used GPT-6 Astra within the Danus system \cite{Danus}, and Claude
(Anthropic), for proof exploration and manuscript preparation.

\end{document}